\documentclass[12pt]{amsart}

\usepackage{amssymb,verbatim}
\usepackage{amsmath,amsfonts}
\usepackage[mathscr]{euscript} % make a nice \Net
\usepackage{amsthm}
\usepackage{url}
\usepackage{graphicx} %to include figure
\usepackage{booktabs,tikz,float,xcolor}
\usepackage{enumitem} %to use nice enumeration with changed indent
\usepackage{hyperref}

\hypersetup{colorlinks} %so the links look nicer
\IfFileExists{bbm.sty}{\usepackage{bbm}}{} % optional, for the characteristic function 1
\usepackage{bm} % for bold greek letter
\usepackage{mathrsfs} %to use \mathscr
\usepackage{cancel} %to make sout to cross things out

\usepackage[colorinlistoftodos]{todonotes}

\RequirePackage{cleveref}
\usepackage{hypcap}
\hypersetup{colorlinks=true, citecolor=darkblue, linkcolor=darkblue}
\definecolor{darkblue}{rgb}{0.0,0,0.7}
\newcommand{\darkblue}{\color{darkblue}}

\definecolor{darkred}{rgb}{0.68,0,0}
\newcommand{\darkred}{\color{darkred}}

\definecolor{darkgreen}{rgb}{0,.28,0}
\newcommand{\darkgreen}{\color{darkgreen}}

\definecolor{magenta}{rgb}{.36, 0, .36}

\newcommand{\defn}[1]{\emph{\darkblue #1}}
\newcommand{\defna}[1]{\emph{\darkred #1}}

\newcommand{\defng}[1]{\emph{\darkgreen #1}}

\setlist[enumerate]{
	label=\textnormal{({\roman*})},
	ref={\roman*}}

\makeatletter
\def\th@plain{%
	\thm@headfont{\normalfont\bfseries}\thm@notefont{\normalfont}
	\itshape % body font
}
\def\th@definition{%
	\thm@headfont{\normalfont\bfseries}\thm@notefont{\normalfont}
	\normalfont % body font
}
\makeatother

\newtheorem{thm}{Theorem}[section]
\newtheorem{lemma}[thm]{Lemma}

\newtheorem*{claim*}{Claim}

\newtheorem{prop}[thm]{Proposition}

\newtheorem{question}[thm]{Question}

\theoremstyle{definition}
\newtheorem{ex}[thm]{Example}

\numberwithin{figure}{section}
\numberwithin{equation}{section}

\def\zz{\mathbb Z}

\def\cc{\mathbb C}

\def\qqq{\mathbb Q}

\def\la{\lambda}

\def\k{\ka}
\def\ka{\vk}

\def\vk{\varkappa}

\def\cB{\mathcal B}

\def\cA{\mathcal A}

\def\<{\langle}
\def\>{\rangle}

\def\y{ {\text {\rm y}  } }

\def\Cat{ {\text {\rm Cat} } }

\def\0{{\mathbf 0}}

\newcommand{\per}{\mathrm{per}}

\def\.{\hskip.06cm\relax}
\def\ts{\hskip.03cm\relax}

\newcommand{\textsu}[1]{\textup{\textsf{#1}}}

\newcommand{\ComCla}[1]{\textup{\textsu{#1}}}
\newcommand{\sharpP}{\ComCla{\#P}}
\newcommand{\SP}{\sharpP}

\DeclareMathOperator{\cJ}{\mathcal{J}}

\DeclareMathOperator{\Imm}{Imm}

\newcommand{\TL}{\mathrm{TL}}
\theoremstyle{plain}
\newtheorem{introtheorem}{Theorem}

\theoremstyle{definition}

\hypersetup{
  pdfauthor={Igor Pak and Daniel Soskin},
  pdftitle={Computational complexity of Temperley--Lieb immanants},
  pdfsubject={Computational complexity of Temperley--Lieb immanants (version 11)}
}
\title[Computational complexity of Temperley--Lieb immanants]
{Computational complexity of Temperley--Lieb immanants}
\date{}

\author[\ts Igor Pak]{Igor Pak}
\address[Igor Pak]{Department of Mathematics, UCLA, Los Angeles, CA 90095.}
\email{\texttt{pak@math.ucla.edu}}

\author[\ts Daniel Soskin]{Daniel Soskin}
\address[Daniel Soskin]{Department of Mathematics, UCLA, Los Angeles, CA 90095.}
\email{\texttt{dsoskin@math.ucla.edu}}

\newenvironment{matrixdisplay}
  {\abovedisplayskip=12pt plus 2pt minus 2pt
   \belowdisplayskip=\abovedisplayskip
   \abovedisplayshortskip=\abovedisplayskip
   \belowdisplayshortskip=\belowdisplayskip
   \[}
  {\]}

\newcommand{\ZMexampleMatrix}[2]{%
  \begingroup
  \ifnum#1=2
    \def\ZMcolwidth{0.86cm}\def\ZMrowheight{-0.31cm}
    \def\ZMentryfont{\scriptsize}
  \else
    \def\ZMcolwidth{0.60cm}\def\ZMrowheight{-0.33cm}
    \def\ZMentryfont{\scriptsize}
  \fi
  \pgfmathtruncatemacro{\ZMwidth}{2*(#1*#1+#1)}
  \pgfmathtruncatemacro{\ZMheight}{2*\ZMwidth}
  \par\bigskip\centering
  \begin{tikzpicture}[x=\ZMcolwidth,y=\ZMrowheight,
      every node/.style={font=\ZMentryfont,inner sep=0.4pt},
      entry/.style={fill=white,inner sep=0.7pt,outer sep=0pt},
      boxed entry/.style={entry,draw=black,line width=0.36pt},
      divider/.style={black!48,line width=0.24pt}]
    \foreach \i in {1,...,#1}{
      \foreach \j in {1,...,#1}{
        \pgfmathtruncatemacro{\col}{2*((\i-1)*#1+\j)-1}
        \node at (\col,-0.24) {$U_{\i\j}$};
        \node at ({\col+1},-0.24) {$V_{\i\j}$};
        \draw[divider] ({\col+1.5},0.52)--({\col+1.5},{\ZMheight+0.48});
      }
      \pgfmathtruncatemacro{\col}{2*(#1*#1+\i)-1}
      \node at (\col,-0.24) {$U_{r_{\i}}$};
      \node at ({\col+1},-0.24) {$V_{r_{\i}}$};
      \ifnum\i<#1
        \draw[divider] ({\col+1.5},0.52)--({\col+1.5},{\ZMheight+0.48});
      \fi
    }
    \foreach \row in {1,...,\ZMheight}{
      \foreach \col in {1,...,\ZMwidth}{
        \fill[black!47] (\col,\row) circle[radius=0.37pt];
      }
    }
    \foreach \i in {1,...,#1}{
      \pgfmathtruncatemacro{\startrow}{(\i-1)*(4*#1+4)}
      \pgfmathtruncatemacro{\xrow}{\startrow+4*#1+2}
      \pgfmathtruncatemacro{\yrow}{\xrow+2}
      \pgfmathtruncatemacro{\pivalue}{mod(\i,#1)+1}
      \node[anchor=east] at (0.36,{\startrow+1}) {$H_{\i}$};
      \node[anchor=east] at (0.36,\xrow) {$x_{\i}$};
      \node[anchor=east] at (0.36,{\xrow+1}) {$H'_{\i}$};
      \node[anchor=east] at (0.36,\yrow) {$y_{\i}$};
      \draw[divider] (0.52,{\startrow+1.5})--({\ZMwidth+0.48},{\startrow+1.5});
      \ifnum\i<#1
        \draw[line width=0.42pt] (0.52,{\yrow+0.5})--({\ZMwidth+0.48},{\yrow+0.5});
      \fi
      \foreach \j in {1,...,#1}{
        \pgfmathtruncatemacro{\row}{\startrow+4*(\j-1)+2}
        \pgfmathtruncatemacro{\col}{2*((\i-1)*#1+\j)-1}
        \pgfmathtruncatemacro{\extra}{2*(#1*#1+\j)-1}
        \node[anchor=east] at (0.36,{\row+1.5}) {$S_{\i\j}$};
        \draw[divider] (0.52,{\row+3.5})--({\ZMwidth+0.48},{\row+3.5});
        \def\outerstyle{entry}\def\middlestyle{entry}
        \ifnum#2=1
          \ifnum\j=\pivalue
            \def\middlestyle{boxed entry}
          \else
            \def\outerstyle{boxed entry}
          \fi
        \fi
        \node[\outerstyle] at (\col,\row) {$1$};
        \node[\middlestyle] at ({\extra+1},{\row+1}) {$1$};
        \node[\middlestyle] at (\extra,{\row+2}) {$1$};
        \node[\outerstyle] at ({\col+1},{\row+3}) {$1$};
        \node[\middlestyle] at (\col,\xrow) {$a_{\i\j}$};
        \node[\middlestyle] at ({\col+1},\yrow) {$1$};
      }
      \ifnum#1=3
        \ifnum#2=1
          \ifcase\i\or\def\groupcolor{red!72!black}
            \or\def\groupcolor{blue!72!black}
            \or\def\groupcolor{green!52!black}\fi
          \foreach \j in {1,...,#1}{
            \pgfmathtruncatemacro{\edge}{2*(#1*#1+\j)-1}
            \draw[\groupcolor,line width=0.45pt]
              ({\edge-0.5},{\startrow+1.5}) rectangle
              ({\edge+1.5},{\xrow-0.5});
          }
        \fi
      \fi
    }
    \draw[line width=0.6pt]
      (0.6,0.48) .. controls (0.45,0.6) and (0.42,0.92) .. (0.42,1.48)
      -- (0.42,{\ZMheight-0.48}) .. controls (0.42,\ZMheight) and
      (0.45,{\ZMheight+0.35}) .. (0.6,{\ZMheight+0.50});
    \draw[line width=0.6pt]
      ({\ZMwidth+0.40},0.48) .. controls ({\ZMwidth+0.55},0.6) and
      ({\ZMwidth+0.58},0.92) .. ({\ZMwidth+0.58},1.48)
      -- ({\ZMwidth+0.58},{\ZMheight-0.48}) .. controls
      ({\ZMwidth+0.58},\ZMheight) and ({\ZMwidth+0.55},{\ZMheight+0.35})
      .. ({\ZMwidth+0.40},{\ZMheight+0.50});
    \ifnum#1=3
      \ifnum#2=1
        \node[rotate=-90] at ({\ZMwidth+0.96},{(\ZMheight+1)/2})
          {The permutation $\pi$ determines the boxed entries in the colored blocks.};
      \fi
    \fi
  \end{tikzpicture}
  \par\bigskip
  \endgroup
}

\newcommand{\TLfour}[2][0]{%
  \begin{tikzpicture}[x=.44cm,y=.44cm,line width=.6pt,baseline=0pt]
  \foreach \a/\b in {#2}{%
    \ifnum\a<5\relax
      \ifnum\b<5\relax
        \draw ({\a-1},2.5) arc[start angle=180,end angle=360,
          x radius={(\b-\a)/2},y radius={.32+.16*(\b-\a)}];
      \else
        \draw ({\a-1},2.5) .. controls ({\a-1},1.48) and
          ({8-\b},1.02) .. ({8-\b},0);
      \fi
    \else
      \draw ({8-\a},0) arc[start angle=0,end angle=180,
        x radius={(\b-\a)/2},y radius={.32+.16*(\b-\a)}];
    \fi}
  \foreach \i in {0,...,3}{%
    \fill (\i,0) circle[radius=1.05pt] (\i,2.5) circle[radius=1.05pt];
    \ifnum#1=1\relax
      \node[above,inner sep=2.8pt,font=\scriptsize] at (\i,2.5)
          {$\number\numexpr1+\i\relax$};
      \node[below,inner sep=2.8pt,font=\scriptsize] at (\i,0)
          {$\number\numexpr8-\i\relax$};
    \fi}
  \end{tikzpicture}}

\newcommand{\ExampleTopLink}{%
  \draw (2,0) arc[start angle=180,end angle=360,x radius=2.5,y radius=1.1];
  \foreach \i in {3,5,10}
    \draw (\i,0) arc[start angle=180,end angle=360,x radius=0.5,y radius=0.5];
  \foreach \i in {1,...,12}
    \node[above=2pt,inner sep=1pt,font=\scriptsize] at (\i,0) {\i};
}

\newcommand{\ExampleTopColoring}{%
  \ExampleTopLink
  \foreach \i in {1,...,12} \draw[fill=white] (\i,0) circle[radius=2.1pt];
  \foreach \i in {1,2,4,5,8,11} \fill (\i,0) circle[radius=2.1pt];
}

\newcommand{\ExampleDefects}{%
  \foreach \i in {1,8,9,12} \draw (\i,0) -- (\i,-1.08);
}

\newcommand{\ExampleBottomColoring}{%
  \foreach \i in {1,...,12}{
    \node[below=2pt,inner sep=1pt,font=\scriptsize] at (\i,-4.55) {\number\numexpr25-\i\relax};
    \ifnum\i<7 \draw[fill=white] (\i,-4.55) circle[radius=2.1pt];
    \else \fill (\i,-4.55) circle[radius=2.1pt]; \fi
  }
}

\begin{document}

\begin{abstract}
We prove that evaluating Temperley--Lieb (TL) immanants indexed by
zigzag permutations is \ts $\sharpP$-hard even on \ts $0/1$ \ts matrices.
For matchings with a bounded number of short arcs,
we give a polynomial-time algorithm for evaluating TL immanants.
\end{abstract}
\maketitle
\vskip-1.5cm
\raggedbottom

\section{Introduction}

\smallskip

\subsection{Beyond the permanent and the determinant}
The determinant can be computed in polynomial time
(see~$\S$\ref{ss:finrem-det}).  Computing the permanent is
\ts $\SP$-complete even for \ts $0/1$ \ts matrices, and the best known
algorithms take exponential time (see~$\S$\ref{ss:finrem-per}).
For the history of these problems in algebraic complexity theory,
see e.g.~\cite{Bur00,Bur26}.

What happens to polynomials which interpolate between the determinant
and the permanent?
Following Stanley~\cite[Sec.~3]{Sta00}, let \ts $f\colon S_n\to\zz$ \ts be
an integer-valued function on the symmetric group, and let
\ts $X=(x_{ij})$ \ts be an \ts $n\times n$ \ts matrix with commuting entries.
The \defn{$f$-immanant} of \ts $X$ \ts is the polynomial
\[
 \Imm_f(X) \ := \ \sum_{w\ts\in\ts S_n} \, f(w) \, x_{1,w(1)} \ts\cdots\ts x_{n,w(n)}\ts.
\]
For example, \ts $f(w)=\operatorname{sgn}(w)$ \ts gives
\ts $\det(X)$, and \ts $f(w)=1$ \ts gives \ts $\per(X)$.

The \defna{classical immanants} \ts correspond to the
\emph{irreducible characters} \. $f=\chi^\la$ \. of the symmetric group,
indexed by partitions \ts $\la$ \ts of \ts $n$.  For the classical theory,
see Littlewood~\cite{Lit40}.
Roughly speaking, the more boxes of \ts $\la$ \ts lie outside the first
column, the harder it is to compute the immanant.
See~$\S$\ref{ss:finrem-imm} for a precise statement and references.

In this paper we study the \defna{Temperley--Lieb (TL) immanants}
\ts introduced by Rhoades and Skandera~\cite{RS05}.
Here \ts $f=f_\k$ \ts is an integer-valued function indexed by a
\emph{noncrossing perfect matching} \ts $\k$ \ts on \ts $2n$ \ts points.
We defer the definitions to Section~\ref{sec:classical}.

The TL immanants belong to Lusztig's dual canonical basis and,
when evaluated on Jacobi--Trudi matrices,
expand in Schur functions with nonnegative coefficients~\cite{RS06,NP25}.
Lam, Postnikov and Pylyavskyy~\cite{LPP07} used this positivity to prove
log-concavity inequalities for Schur functions.  More recently, Chan,
Chen and the authors~\cite{CCPS26} used TL immanants to prove
Schur-positive extensions of the Ahlswede--Daykin inequality.

We prove that evaluating TL immanants is \ts $\SP$-hard even on \ts $0/1$ \ts
matrices.  The zigzag matchings used in our proof have many
\emph{short arcs}, i.e., arcs joining consecutive vertices along the
boundary (see Figure~\ref{fig:d4}).  For matchings with a bounded number
of short arcs, we show that the corresponding TL immanants can be computed
in polynomial time.\footnote{This family includes the determinant as a special case.}
To our knowledge, these are the first complexity results for TL immanants.

\smallskip

\subsection{Main results}
Following Rhoades and Skandera~\cite{RS05}, we index each TL immanant
\ts $\Imm_\k$ \ts by a noncrossing perfect matching \ts $\k$ \ts on two rows
of \ts $n$ \ts vertices each.  We number the vertices clockwise, starting at
the top left.  The matching consisting of vertical strands gives the
determinant.  We show that the permanent of any \ts $0/1$ \ts matrix can be
computed in polynomial time from a single evaluation of the TL immanant
indexed by the zigzag matching~$D_m$.

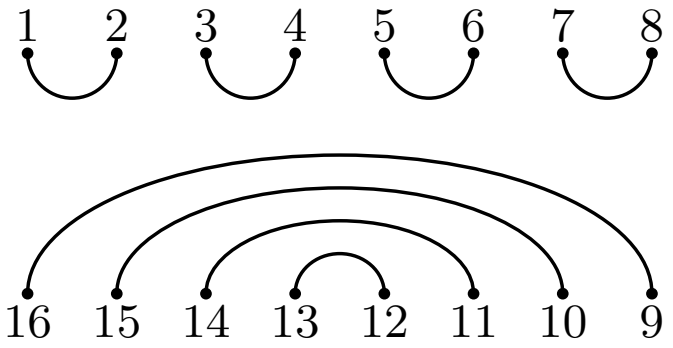
\begin{figure}[H]
  \centering
  \begin{tikzpicture}[x=0.59cm,y=0.53cm,line width=0.65pt]
    \foreach \i in {0,2,4,6}
      \draw (\i,3) arc[start angle=180,end angle=360,x radius=0.5,y radius=0.56];
    \foreach \i in {0,1,2,3}{
      \pgfmathsetmacro{\rx}{3.5-\i}
      \pgfmathsetmacro{\ry}{0.50+0.41*(3-\i)}
      \draw (\i,0) arc[start angle=180,end angle=0,x radius=\rx,y radius=\ry];
    }
    \foreach \i in {0,...,7}{
      \fill (\i,3) circle[radius=1.1pt] (\i,0) circle[radius=1.1pt];
      \node[above=1pt,inner sep=1pt,font=\scriptsize] at (\i,3)
        {\number\numexpr\i+1\relax};
      \node[below=1pt,inner sep=1pt,font=\scriptsize] at (\i,0)
        {\number\numexpr16-\i\relax};
    }
  \end{tikzpicture}
  \caption{The zigzag matching $D_4\ts$.}
  \label{fig:d4}
\end{figure}

The zigzag matching \ts $D_m$ \ts has \ts $m$ \ts adjacent arcs in the top row
and \ts $m$ \ts nested arcs in the bottom row, so \ts $n=2m$
(see Figure~\ref{fig:d4}).  Write \ts $Z_m(X) \ts:=\ts \Imm_{D_m}(X)$ \ts for the
corresponding TL immanant.  Our first main result is the following.

\smallskip
\begin{introtheorem}\label{thm:intro-zigzag}
Exact evaluation of the family \ts $(Z_m)_{m\ge1}$ \ts is \ts $\sharpP$-hard
even on \ts $0/1$ \ts matrices.  More precisely, let \ts $A$ \ts be an
\ts $N\times N$ \ts integer matrix and let \ts $m=2N(N+1)$.
In polynomial time one can construct a matrix \ts $B:=B(A)$ \ts of order
\ts $2m$ \ts using only \ts $0$, \ts $1$ \ts and entries of \ts $A$, such that
\[
 Z_m(B) \ = \ \per(A)\ts.
\]
\end{introtheorem}

\smallskip

To prove Theorem~\ref{thm:intro-zigzag}, we first give an expansion of
the zigzag immanant into products of complementary minors, in the spirit
of the Cauchy--Binet formula (Proposition~\ref{prop:minor}).  We then
adapt Ivanov's construction~\cite[Sec.~II]{Iva17} to obtain \ts $B$ \ts from
\ts $A=(a_{ij})$.  In the expansion of \ts $Z_m(B)$, each permutation
\ts $\pi\in S_N$ \ts contributes the monomial
\ts $a_{1,\pi(1)}\ts\cdots\ts a_{N,\pi(N)}$ \ts with coefficient \ts $1$.
These are the only surviving terms, so their sum is \ts $\per(A)$.

\smallskip

In view of Theorem~\ref{thm:intro-zigzag}, it is natural to ask which
families of matchings give TL immanants computable in polynomial time.
Following the approach of \defng{parameterized counting complexity}
(see e.g.~\cite{Cur18,CFK+15,Roth26}), we take the number of short arcs
as our parameter.
A \defn{short arc} joins two consecutive vertices in cyclic order.
For example, the zigzag matching \ts $D_m$ \ts has \ts $m+1$ \ts short arcs.
In the matching corresponding to the determinant, only the two outermost
vertical strands are short when \ts $n\ge2$.  Our second main result
is the following.

\smallskip
\begin{introtheorem}\label{thm:short-arcs}
Let \ts $\k$ \ts be a noncrossing perfect matching on \ts $2n$ \ts vertices with \ts $d$ \ts short arcs
and let \ts $X\in\qqq^{n\times n}$. Given \ts $\k$ \ts and \ts $X$, one can compute
\ts $\Imm_\k(X)$ \ts exactly in \ts $n^{O(d)}\,L^{O(1)}$ \ts bit operations, where \ts $L$ \ts is
the total binary encoding length of the pairs in \ts $\k$ \ts and of the
numerators and denominators of the entries of \ts $X$.  In particular, for
fixed \ts $d$ \ts the running time is polynomial in \ts $L$.
\end{introtheorem}

For \ts $d\ge3$, we reduce the problem to a linear system with
\ts $(n+1)^{d-3}$ \ts equations and at most as many unknowns
(Lemma~\ref{lem:short-arc-evaluations}).  For \ts $d\le3$, a single determinant suffices.

\smallskip

\subsection{Paper structure}\label{ss:intro-structure}
We start with standard definitions and notation for the Temperley--Lieb
algebra and TL immanants in Section~\ref{sec:classical}, including a brief
discussion of the Rhoades--Skandera identity for products of complementary
minors (Theorem~\ref{thm:compminor}).  We use this identity in both proofs.

The proof of Theorem~\ref{thm:intro-zigzag} has two steps.
In Section~\ref{sec:preliminary-results}, we use the
\defng{cancellation lemma} (Lemma~\ref{lem:cancel}) to express the
zigzag immanant as a signed sum of products of complementary minors
(Proposition~\ref{prop:minor}).  In Section~\ref{sec:ivanov-construction},
we recover the permanent by adapting Ivanov's construction.
Appendix~\ref{app:examples} illustrates this construction for \ts $N=2,3$.

We prove Theorem~\ref{thm:short-arcs} in Section~\ref{sec:short-arcs}.
The proof is based on a determinantal identity
(Lemma~\ref{lem:boundary-determinant}) and a substitution determined
by the short arcs of the matching.  We conclude with final remarks and
open problems in Section~\ref{sec:final-remarks}.  In~$\S$\ref{ss:log-arcs},
we ask whether TL immanants for a family of matchings with logarithmically
many short arcs can be computed in polynomial time.

\medskip

\section{Notation, definitions and background}
\label{sec:classical}
Rhoades and Skandera~\cite[Prop.~4.3]{RS05} expressed products of
complementary minors as sums of Temperley--Lieb immanants.
In \ts $\S$\ref{sec:complementary-minor-identity}, we use their identity
to express the zigzag immanant as a signed sum of such products.

\smallskip

\subsection{Basic notation}
Let \ts $[n] \ts:=\ts \{1,\ldots,n\}$ \ts for \ts $n\ge1$, and let \ts $[0] \ts:=\ts \varnothing$.
For \ts $I\subseteq[n]$, write \ts $\bar I \ts:=\ts [n]\setminus I$ \ts and
\ts $\Sigma(I) \ts:=\ts \sum_{p\in I}\ts p$. For a matrix \ts $X=(x_{ij})$, let \ts $X_{I,J}$ \ts
denote the submatrix with row indices \ts $I$ \ts and column indices \ts $J$, both
taken in increasing order. We write \ts $X[I,\cdot]$ \ts for the submatrix
with row indices \ts $I$ \ts and all columns, in their original order.

Let \ts $S_n$ \ts denote the symmetric group on \ts $[n]$, and let \ts $s_i=(i,i+1)$ \ts
be the adjacent transposition for \ts $1\le i<n$. We write a permutation
\ts $w\in S_n$ \ts in one-line notation as \ts $(w(1),\ldots,w(n))$. Its length
\ts $\ell(w)$ \ts is its number of inversions. A \defn{reduced word} for \ts $w$ \ts
is an expression \ts $w=s_{i_1}\ts\cdots\ts s_{i_r}$ \ts with \ts $r=\ell(w)$.
Following Rhoades and Skandera~\cite{RS05}, we multiply permutations
from \emph{left to right}, so \ts $(uv)(i)=v(u(i))$.

\smallskip

\subsection{Temperley--Lieb algebra}\label{sec:tl-algebra}
For a fixed \ts $\xi\in\cc$, the \defn{Temperley--Lieb algebra} \ts $\TL_n(\xi)$ \ts is the
\ts $\cc$-algebra generated by \ts $t_1,\ldots,t_{n-1}$ \ts subject to the relations
\begin{equation}\label{eq:TL-relations}
 t_i^2 \, = \, \xi\ts t_i\ts,\qquad
 t_i\ts t_j\ts t_i \, = \, t_i \quad (|i-j|=1)\ts,\qquad
 t_i\ts t_j \, = \, t_j\ts t_i \quad (|i-j|\ge2)\ts.
\end{equation}
Temperley and Lieb introduced this algebra in~\cite{TL71}.
We use its basis of planar diagrams as in~\cite[Sec.~3]{RS05}. Place \ts $2n$ \ts points in
two rows of \ts $n$ \ts points each.  From left to right, label the top row
\ts $1,2,\ldots,n$ \ts and the bottom row \ts $2n,2n-1,\ldots,n+1$.  A \defn{diagram} \ts $\k$ \ts
is a perfect matching of these \ts $2n$ \ts points by \ts $n$ \ts nonintersecting strands.
A \defn{cup} joins two vertices in the same row, and a \defn{through-strand}
joins vertices in different rows. In terms of the labels, there are no two edges \ts $\{a,b\}$ \ts and \ts $\{c,d\}$ \ts
with \ts $a<c<b<d$. Denote the set of diagrams by \ts $\cB_n$. Its cardinality is
the \defn{Catalan number} \ts $\Cat(n)=\frac{1}{n+1}\ts\binom{2n}{n}$.

\begin{figure}[H]
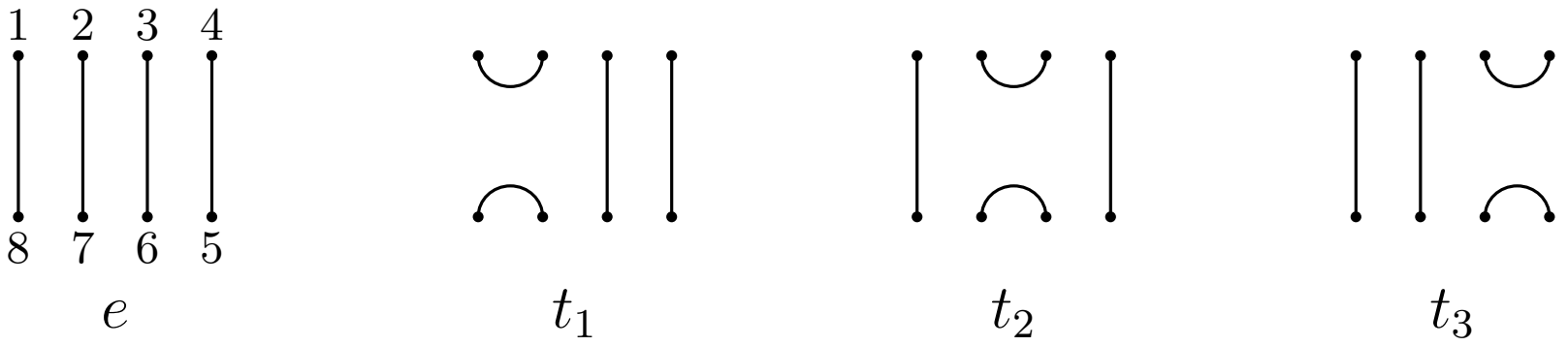

\centering
\begin{tabular}{c@{\hspace{1.6cm}}c@{\hspace{1.6cm}}c@{\hspace{1.6cm}}c}
 \TLfour[1]{1/8,2/7,3/6,4/5} & \TLfour{1/2,3/6,4/5,7/8}
 & \TLfour{1/8,2/3,4/5,6/7} & \TLfour{1/8,2/7,3/4,5/6} \\[1pt]
 $e$ & $t_1$ & $t_2$ & $t_3$
\end{tabular}
\caption{The unit and the multiplicative generators of $\TL_4(2)$.}
\label{fig:generators}
\end{figure}

\begin{figure}[H]
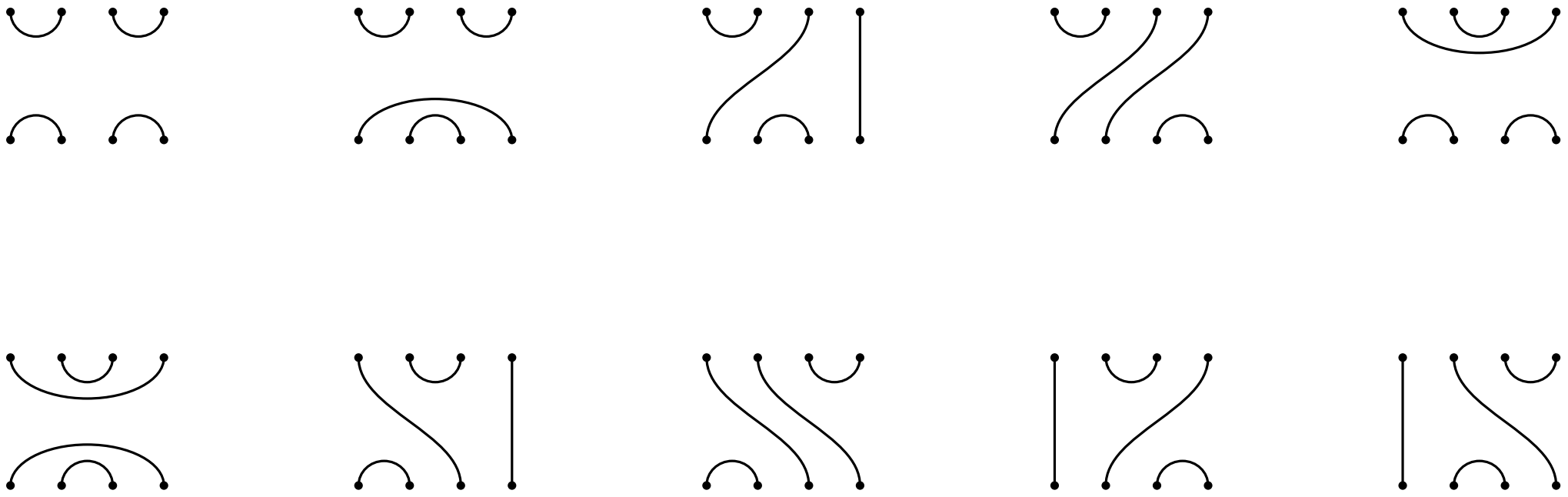

\centering
\begin{tabular}{c@{\hspace{1.6cm}}c@{\hspace{1.6cm}}c@{\hspace{1.6cm}}c@{\hspace{1.6cm}}c}
 \TLfour{1/2,3/4,5/6,7/8} & \TLfour{1/2,3/4,5/8,6/7}
 & \TLfour{1/2,3/8,4/5,6/7} & \TLfour{1/2,3/8,4/7,5/6}
 & \TLfour{1/4,2/3,5/6,7/8} \\[48pt]
 \TLfour{1/4,2/3,5/8,6/7} & \TLfour{1/6,2/3,4/5,7/8}
 & \TLfour{1/6,2/5,3/4,7/8} & \TLfour{1/8,2/3,4/7,5/6}
 & \TLfour{1/8,2/5,3/4,6/7}
\end{tabular}
\caption{The other ten basis diagrams in $\cB_4$.  In all, there are
$\Cat(4)=14$ diagrams.}
\label{fig:other-basis}
\end{figure}

To form the product \ts $\k\k'$ \ts of two diagrams, place \ts $\k$ \ts above
\ts $\k'$, identify the second row of \ts $\k$ \ts with the first row of
\ts $\k'$, and replace each closed loop formed in the middle by a factor
\ts $\xi$. The unit is the diagram \ts $e$ \ts with edges \ts $\{j,2n+1-j\}$ \ts for
\ts $1\le j\le n$. The diagram \ts $t_i$ \ts has the two edges \ts $\{i,i+1\}$ \ts and
\ts $\{2n-i,2n+1-i\}$, together with \ts $\{j,2n+1-j\}$ \ts for all
\ts $j\notin\{i,i+1\}$. Figures~\ref{fig:generators} and~\ref{fig:other-basis}
show the case \ts $n=4$.

% Each edge is specified by its clockwise boundary labels.

\smallskip

\subsection{Temperley--Lieb immanants}\label{sec:classical-tl-imm}
More generally, we allow \ts $f\colon S_n\to\cc$.  As in the introduction,
the \ts $f$-immanant of a matrix \ts $X=(x_{ij})$ \ts with commuting entries is
\begin{equation}\label{eq:f-imm}
 \Imm_f(X) \ := \ \sum_{w\ts\in\ts S_n} \, f(w) \, x_{1,w(1)} \ts\cdots\ts x_{n,w(n)}\ts.
\end{equation}

From now on let \ts $\xi=2$. There is a natural surjection
\begin{equation}\label{eq:TL-surjection}
 \theta \colon \, \cc[S_n] \ \longrightarrow \ \TL_n(2)\ts,
 \qquad s_i \ \longmapsto \ t_i \ts-\ts e\ts.
\end{equation}
Since the diagrams in \ts $\cB_n$ \ts form
a basis of \ts $\TL_n(2)$, for every \ts $w\in S_n$ \ts we have a unique expansion
\begin{equation}\label{eq:TL-f}
 \theta(w) \ = \ \sum_{\k\ts\in\ts\cB_n} \, f_\k(w) \, \k\ts.
\end{equation}
This defines an integer-valued function \ts $f_\k\colon S_n\to\zz$ \ts for each diagram
\ts $\k$.  Following Rhoades and Skandera~\cite[Sec.~3]{RS05}, we
define the \defn{Temperley--Lieb immanant} corresponding to \ts $\k$ \ts by
\begin{equation}\label{eq:imm}
 \Imm_\k(X) \ := \ \Imm_{f_\k}(X)
 \ = \ \sum_{w\ts\in\ts S_n} \, f_\k(w) \, x_{1,w(1)} \ts\cdots\ts x_{n,w(n)}\ts.
\end{equation}

A permutation \ts $v\in S_n$ \ts is \defn{$321$-avoiding} if there are no positions \ts $a<b<c$ \ts
with \ts $v(a)>v(b)>v(c)$. For such a permutation, choose a reduced word
\ts $v=s_{i_1}\ts\cdots\ts s_{i_r}$ \ts and set \ts $\k_v=t_{i_1}\ts\cdots\ts t_{i_r}$.
This product is a basis diagram independent of the reduced word.
The map \ts $v\mapsto\k_v$ \ts is a bijection from the \ts $321$-avoiding
permutations in \ts $S_n$ \ts to \ts $\cB_n$~\cite[Sec.~3]{RS06}.

For example, the zigzag matching \ts $D_m$ \ts corresponds to the
\ts $321$-avoiding permutation (see Lemma~\ref{q:dm-permutation})
\[
 u \ = \ (m+1,1,\ts m+2,2,\ts\ldots,\ts 2m,m) \ \in \ S_{2m}\ts.
\]

\smallskip
\begin{ex}
The unit diagram gives the determinant. For a reduced word
\ts $w=s_{i_1}\ts\cdots\ts s_{i_\ell}$, expand
\ts $\theta(w)=(t_{i_1}-e)\ts\cdots\ts (t_{i_\ell}-e)$. In each term using some \ts $t_i$,
the top cup of the first chosen generator survives in the product, so the
resulting diagram has an edge inside its top row. The term obtained by
choosing \ts $-e$ \ts in every factor therefore gives
\ts $f_e(w)\ts=\ts(-1)^\ell\ts=\ts\operatorname{sgn}(w)$. Hence \ts $\Imm_e(X)=\det(X)$.
\end{ex}

\smallskip

\subsection{Products of complementary minors}
The rows and columns of \ts $X$ \ts correspond to the top and bottom vertices
of a diagram, respectively.  Thus row \ts $i$ \ts corresponds to vertex \ts $i$,
and column \ts $j$ \ts to vertex \ts $2n+1-j$.
For \ts $I,J\subseteq[n]$ \ts with \ts $|I|=|J|$, set
\[
 K(I,J) \ := \ I \,\cup\, \{2n+1-j \ts:\ts j\in\bar J\} \ \subseteq \ [2n]\ts.
\]
Following~\cite[Sec.~4]{RS05}, a diagram \ts $\k\in\cB_n$ \ts is \defn{compatible}
with \ts $(I,J)$ \ts if every edge joins a vertex in \ts $K(I,J)$ \ts to a vertex outside
\ts $K(I,J)$. Equivalently, color the vertices in \ts $K(I,J)$ \ts black and the
others white. Every strand of a compatible diagram joins opposite colors.
Write \ts $\Theta(I,J)$ \ts for the set of compatible diagrams.

\smallskip
\begin{thm}[Rhoades--Skandera {\cite[Prop.~4.3]{RS05}}]\label{thm:compminor}
For every \ts $n\times n$ \ts matrix \ts $X$ \ts and all \ts $I,J\subseteq[n]$ \ts with \ts $|I|=|J|$,
\begin{equation}\label{eq:rs}
 \det(X_{I,J}) \, \det(X_{\bar I,\bar J})
 \ = \ \sum_{\k\ts\in\ts\Theta(I,J)} \, \Imm_\k(X)\ts.
\end{equation}
\end{thm}

\medskip

\section{Preliminary results}
\label{sec:preliminary-results}

\smallskip

\subsection{The diagram \texorpdfstring{$D_m$}{Dm}}
For \ts $m\ge1$ \ts let \ts $n=2m$. The \defn{zigzag diagram} \ts $D_m\in\cB_n$ \ts has \ts $2m$ \ts vertices in each row,
with positions counted from left to right. In the top row the cups of \ts $D_m$ \ts are
\ts $(1,2),(3,4),\ldots,(2m-1,2m)$. In the bottom row they are
\ts $(1,2m),(2,2m-1),\ldots,(m,m+1)$. Thus all top cups are adjacent and all
bottom cups are nested (see Figure~\ref{fig:d4}).

\begin{figure}[!ht]
\centering
\begin{tikzpicture}[x=.44cm,y=.47cm,line width=.62pt, wiring/.style={xshift=-5.4cm},
    every node/.style={inner sep=1pt,font=\small}]
  \foreach \layer in {1,...,4}{
    \pgfmathsetmacro{\topY}{(4-\layer)*1.50+1.14}
    \pgfmathsetmacro{\bottomY}{(4-\layer)*1.50}
    \pgfmathtruncatemacro{\lastPair}{5-\layer}
    \foreach \pair in {1,...,\lastPair}{
      \pgfmathtruncatemacro{\leftX}{\layer+2*\pair-2}
      \begin{scope}[wiring]
        \draw (\leftX,\topY) -- ({\leftX+1},\bottomY)
              ({\leftX+1},\topY) -- (\leftX,\bottomY);
      \end{scope}
      \draw (\leftX,\topY)
        arc[start angle=180,end angle=360,x radius=.5,y radius=.43];
      \draw (\leftX,\bottomY)
        arc[start angle=180,end angle=0,x radius=.5,y radius=.43];
    }
    \foreach \col in {1,...,8}{
      \pgfmathtruncatemacro{\outside}{(\col<\layer)||(\col>9-\layer)}
      \begin{scope}[wiring]
        \ifnum\outside=1\relax
          \draw (\col,\topY) -- (\col,\bottomY);
        \fi
        \ifnum\layer<4\relax
          \draw (\col,\bottomY) -- (\col,{\bottomY-.36});
        \else
          \fill (\col,\bottomY) circle[radius=.83pt];
        \fi
        \ifnum\layer=1\relax
          \fill (\col,\topY) circle[radius=.83pt];
          \node[above=1.5pt,font=\scriptsize] at (\col,\topY) {$\col$};
        \fi
      \end{scope}
      \ifnum\outside=1\relax
        \draw (\col,\bottomY)--(\col,\topY);
      \fi
      \fill (\col,\bottomY) circle[radius=.83pt] (\col,\topY) circle[radius=.83pt];
      \ifnum\layer=1\relax
        \node[above=1.5pt,font=\scriptsize] at (\col,\topY) {$\col$};
      \fi
    }
    \foreach \gen/\panel in {s/wiring,t/{}}{
      \ifcase\layer\or\def\layerword{\gen_1\gen_3\gen_5\gen_7}
        \or\def\layerword{\gen_2\gen_4\gen_6}
        \or\def\layerword{\gen_3\gen_5}
        \or\def\layerword{\gen_4}\fi
      \begin{scope}[\panel]
        \node[anchor=east] at (.55,{(\topY+\bottomY)/2}) {$\layerword$};
      \end{scope}
    }
  }
  \node at (9.30,2.82) {$=$};
  \begin{scope}[xshift=4.43cm]
    \foreach \col in {1,...,8}{
      \node[above=1.5pt,font=\scriptsize] at (\col,5.64) {$\col$};
      \fill (\col,5.64) circle[radius=.83pt] (\col,0) circle[radius=.83pt];
    }
    \foreach \leftX in {1,3,5,7}
      \draw (\leftX,5.64) arc[start angle=180,end angle=360,x radius=.5,y radius=.43];
    \foreach \leftX in {1,2,3,4}{
      \draw (\leftX,0)
        arc[start angle=180,end angle=0,x radius={4.5-\leftX},y radius={.44+.67*(4-\leftX)}];
    }
  \end{scope}
\end{tikzpicture}
\caption{The four layers for $m=4$. On the left, $s_i$ crosses the wires
at positions $i$ and $i+1$. Replacing each crossing by the diagram $t_i$
gives the layers in the middle. Their product is $D_4$ on the right.}
\label{q:layers}
\end{figure}
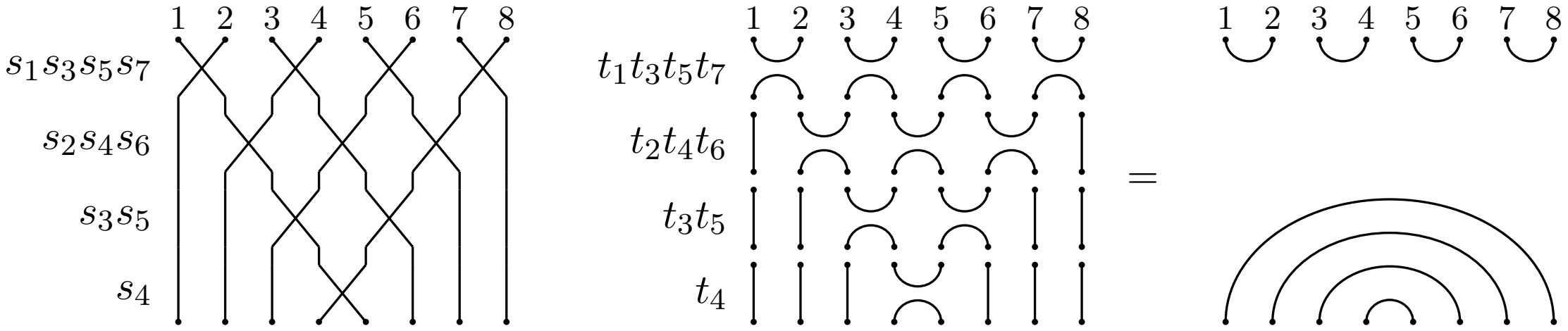

\smallskip
\begin{lemma}\label{q:dm-permutation}
The diagram \ts $D_m$ \ts is indexed by the \ts $321$-avoiding permutation
\[
 u \ = \ (m+1,1,\ts m+2,2,\ts\ldots,\ts 2m,m) \ \in \ S_{2m}
\]
in one-line notation. Its length is \ts $\ell(u)=\binom{m+1}{2}$.
\end{lemma}
\begin{proof}
The entries of \ts $u$ \ts in odd positions are increasing, as are those
in even positions.  Thus \ts $u$ \ts avoids \ts $321$.  The odd positions contribute
\ts $m,m-1,\ldots,1$ \ts inversions, respectively.  Hence
\ts $\ell(u)=\binom{m+1}{2}$.  We have the reduced decomposition
\[
 u \ = \ \prod_{r=1}^m \, (s_r\ts s_{r+2} \ts\cdots\ts s_{2m-r})\ts.
\]
Indeed, the wire starting at \ts $2i-1$ \ts moves \ts $m+1-i$ \ts places to
the right, and the wire starting at \ts $2i$ \ts moves \ts $i$ \ts places to
the left.  Replacing each \ts $s_i$ \ts by \ts $t_i$ \ts gives
\[
 \prod_{r=1}^m \, (t_r\ts t_{r+2} \ts\cdots\ts t_{2m-r}) \ = \ D_m\ts.
\]
After layer \ts $r$, the bottom row has \ts $r-1$ \ts nested outer cups
and adjacent pairs in positions \ts $r,\ldots,2m+1-r$.  Each successive
layer joins the adjacent pairs into one more outer cup and creates new
adjacent pairs inside it.  Figure~\ref{q:layers} illustrates the case \ts $m=4$.
\end{proof}

\smallskip

\subsection{Top links}
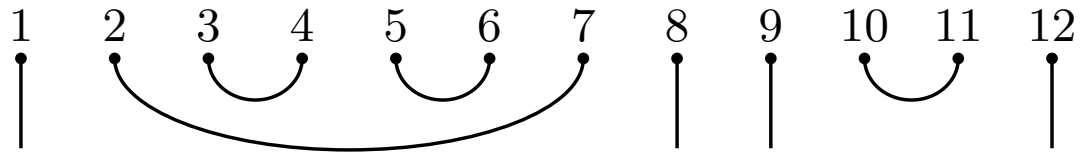
\begin{figure}[H]
\centering
\begin{tikzpicture}[x=0.62cm,y=0.55cm,line width=0.65pt]
  \ExampleDefects
  \ExampleTopLink
  \foreach \i in {1,...,12} \fill (\i,0) circle[radius=1.1pt];
\end{tikzpicture}
\caption{A top link $M$ for $m=6$. The four defects are $1,8,9,12$.}
\label{fig:top-link}
\end{figure}

Fix \ts $n=2m$ \ts and \ts $J=[m]$. The cups in the top row of a diagram form a
\defn{top link} \ts $M$, a noncrossing partial matching with no unmatched
vertex inside a cup. Its unmatched vertices are called \defn{defects}.
If \ts $M$ \ts has \ts $r$ \ts cups, it has \ts $2(m-r)$ \ts defects (Figure~\ref{fig:top-link}).

\begin{figure}[H]
\centering
\begin{tikzpicture}[x=0.62cm,y=0.55cm,line width=0.65pt]
  \ExampleDefects
  \ExampleTopColoring
\end{tikzpicture}
\caption{The link of Figure~\ref{fig:top-link} with the vertices of
  $I=\{1,2,4,5,8,11\}$ colored black. This set consists of the first
  two defects and one endpoint of each of the four cups.}
\label{fig:coloring}
\end{figure}
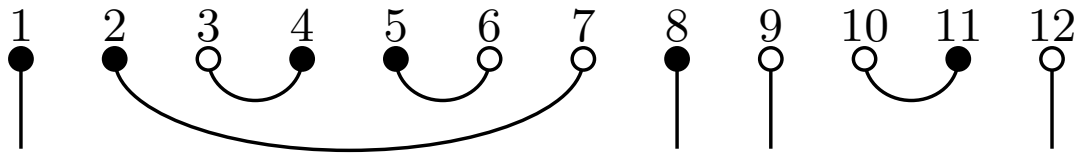

An \ts $m$-subset of \ts $[2m]$ \ts is \defn{admissible} for \ts $M$ \ts if it
contains one endpoint of each cup and the first \ts $m-r$ \ts defects from
the left.  Write \ts $\cJ(M)$ \ts for the set of all such subsets.
The \ts $r$ \ts choices of endpoints are independent, so \ts $|\cJ(M)|=2^r$.
Figure~\ref{fig:coloring} shows one such choice.

\smallskip
\begin{lemma}\label{lem:surv}
Fix a top link \ts $M$ \ts with \ts $r$ \ts cups.
\begin{enumerate}
  \item For every \ts $I\in\cJ(M)$, exactly one diagram in \ts $\Theta(I,[m])$ \ts
    has top link \ts $M$.
  \item This diagram is the same for every such \ts $I$.
  \item For every \ts $m$-subset \ts $I\subseteq[2m]$ \ts outside \ts $\cJ(M)$, no diagram
    in \ts $\Theta(I,[m])$ \ts has top link \ts $M$.
\end{enumerate}
\end{lemma}

\begin{figure}[!htbp]
\centering

\begin{tikzpicture}[x=0.62cm,y=0.55cm,line width=0.65pt]
  \ExampleDefects
  \ExampleTopColoring
  \ExampleBottomColoring

  \draw[->] (12.8,-2.275) -- (14.2,-2.275);
  \begin{scope}[shift={(14,0)}]
    \foreach \i in {1,12} \draw (\i,0) -- (\i,-4.55);
    \foreach \a/\b in {8/2,9/11}
      \draw (\a,0) -- (\a,-1.10)
        .. controls (\a,-1.95) and (\b,-2.25) .. (\b,-3.10)
        -- (\b,-4.55);
    \foreach \a/\rx/\ry in {3/3.5/1.35,4/2.5/1.00,5/1.5/0.67,6/0.5/0.35}
      \draw (\a,-4.55) arc[start angle=180,end angle=0,x radius=\rx,y radius=\ry];
    \ExampleTopColoring
    \ExampleBottomColoring
  \end{scope}
\end{tikzpicture}
\caption{The coloring on the left determines the unique diagram in
$\Theta(I,[m])$ with top link $M$, shown on the right.}
\label{fig:survivor}
\end{figure}
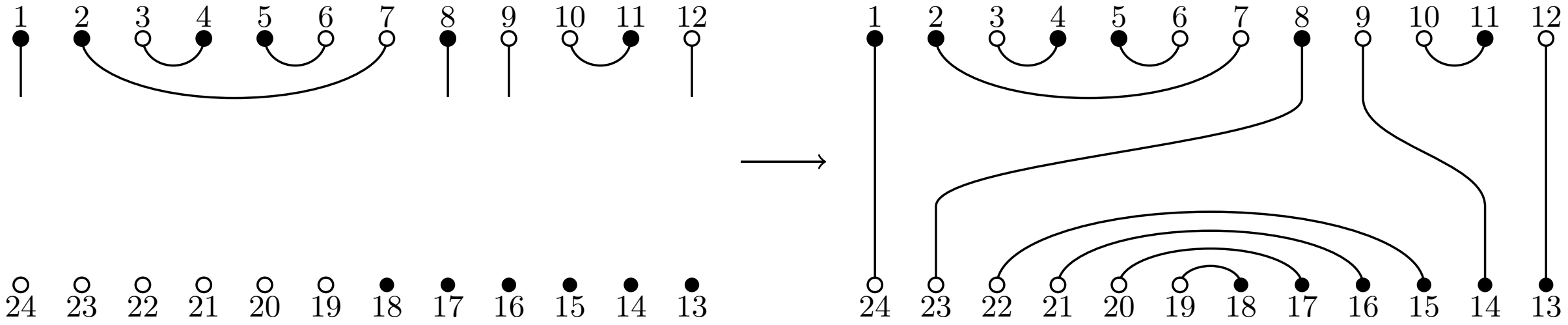

\begin{proof}
The \ts $r$ \ts top cups leave \ts $2(m-r)$ \ts through-strands, so there are
\ts $r$ \ts bottom cups.  The left half of the bottom row is white and the
right half is black.  Thus every bottom cup spans the midpoint and
encloses no endpoint of a through-strand.  The bottom cups are therefore
nested and centered.  The through-strands join the remaining vertices
in order from left to right.  Hence the first \ts $m-r$ \ts defects must be
black and the others white.  Together with the condition on the top cups,
this is precisely \ts $I\in\cJ(M)$ (see Figure~\ref{fig:survivor}).
\end{proof}

\smallskip

\subsection{Weight of a subset}
For an \ts $m$-element subset \ts $I=\{i_1<\cdots<i_m\}\subseteq[2m]$ \ts and \ts $p\in[2m]$, define the \defn{height at position \ts $p$} by
\[
 h_p \ := \ \#\{j\in[p-1] \ts:\ts j\notin I\}
       \ - \ \#\{j\in[p-1] \ts:\ts j\in I\}\ts.
\]
Define the \defn{weight} of \ts $I$ \ts by
\begin{equation}\label{eq:weight}
 \ell(I) \ := \ \prod_{s=1}^m \,
 \left(\left\lfloor\frac{i_s}{2}\right\rfloor \ts-\ts s \ts+\ts 1\right)
 \ = \ \prod_{p\ts\in\ts I} \, \left\lceil\frac{h_p}{2}\right\rceil\ts.
\end{equation}
Indeed, if \ts $p=i_s$, there are \ts $s-1$ \ts elements of
\ts $I$ \ts and \ts $p-s$ \ts elements outside \ts $I$ \ts before \ts $p$. Hence \ts $h_p=p-2s+1$ \ts and
\[
 \left\lceil\frac{h_p}{2}\right\rceil
 \ = \ \left\lceil\frac{p-2s+1}{2}\right\rceil
 \ = \ \left\lfloor\frac p2\right\rfloor \ts-\ts s \ts+\ts 1\ts.
\]

\smallskip
\begin{lemma}[Cancellation]\label{lem:cancel}
Let \ts $M$ \ts be a top link on \ts $[2m]$ \ts and set
\[
 \Phi(M) \ := \ \sum_{I\ts\in\ts\cJ(M)} \, (-1)^{\Sigma(I)} \, \ell(I)\ts.
\]
Then
\[
 \Phi(M) \ = \ \begin{cases}
  1\ts, & M \,=\, \{(1,2),(3,4),\ldots,(2m-1,2m)\}\ts,\\
  0\ts, & \text{otherwise}\ts.
 \end{cases}
\]
\end{lemma}

\begin{proof}
Suppose first that \ts $M$ \ts has a defect, and let \ts $p$ \ts be the
leftmost defect.  Every \ts $I\in\cJ(M)$ \ts contains \ts $p$.
Since no cup encloses \ts $p$, the vertices to its left form cups,
each with one endpoint in \ts $I$.  Thus \ts $h_p=0$ \ts and
\ts $\ell(I)=0$ \ts by~\eqref{eq:weight}.

Now suppose that \ts $M$ \ts has no defects.  Delete an innermost cup
\ts $(a,a+1)$ \ts and relabel the remaining vertices in order to obtain
\ts $M'$.  Each \ts $I'\in\cJ(M')$ \ts gives two sets \ts $I\in\cJ(M)$,
according to the choice of endpoint.  Deletion preserves the heights
and parities of the remaining vertices, since it removes one selected
and one unselected vertex.  If the chosen endpoint has rank \ts $s$ \ts in \ts $I$,
the two signed factors in~\eqref{eq:weight} add up to
\[
 (-1)^a \, \left(\left\lfloor\frac a2\right\rfloor-s+1\right)
 \ + \ (-1)^{a+1} \, \left(\left\lfloor\frac{a+1}2\right\rfloor-s+1\right)
 \ = \ \begin{cases}
          1\ts,& a\ \text{odd}\ts,\\
          0\ts,& a\ \text{even}\ts.
        \end{cases}
\]
Thus \ts $\Phi(M)=0$ \ts for even \ts $a$, and \ts $\Phi(M)=\Phi(M')$ \ts
for odd \ts $a$.  In the latter case, \ts $M$ \ts pairs consecutive
vertices if and only if \ts $M'$ \ts does.  The result follows by induction,
since \ts $\Phi(\varnothing)=1$ \ts for \ts $m=0$.
\end{proof}

\smallskip

\subsection{The complementary-minor identity}
\label{sec:complementary-minor-identity}
To construct the matrix \ts $B$ \ts in Theorem~\ref{thm:intro-zigzag}, we first
express \ts $Z_m(X)$ \ts as a linear combination of products of complementary minors.
Theorem~\ref{thm:compminor} expands each such product as a sum of TL immanants.
We fix \ts $J=[m]$ \ts and sum over the row sets \ts $I$ \ts with weights
\ts $(-1)^{\Sigma(I)}\,\ell(I)$. By Lemmas~\ref{lem:surv} and~\ref{lem:cancel},
all immanants except \ts $Z_m(X)$ \ts cancel, and \ts $Z_m(X)$ \ts has coefficient~$1$.

\smallskip
\begin{prop}[Minor expansion]\label{prop:minor}
For every matrix \ts $X$ \ts of order \ts $2m$ \ts and \ts $J=[m]$,
\begin{equation}\label{eq:minor}
 Z_m(X) \ = \ \sum_{\substack{I\subseteq[2m]\\|I|=m}}
    \, (-1)^{\Sigma(I)} \, \ell(I) \,
    \det(X_{I,J}) \, \det(X_{\bar I,\bar J})\ts.
\end{equation}
\end{prop}

\begin{proof}
Apply Theorem~\ref{thm:compminor} to each product of complementary minors
on the right-hand side of~\eqref{eq:minor}. Interchanging the order of
summation gives
\[
 \sum_{|I|=m} \, (-1)^{\Sigma(I)} \, \ell(I) \,
      \sum_{\k\ts\in\ts\Theta(I,J)} \, \Imm_\k(X)
 \ = \ \sum_{\k\ts\in\ts\cB_{2m}} \, \Imm_\k(X) \,
      \sum_{\substack{|I|=m\\\k\in\Theta(I,J)}} \, (-1)^{\Sigma(I)} \, \ell(I)\ts.
\]
For each top link \ts $M$, Lemma~\ref{lem:surv} gives a unique diagram
with top link \ts $M$ \ts that occurs in this sum.  It occurs precisely for
\ts $I\in\cJ(M)$, so its coefficient is \ts $\Phi(M)$.
By Lemma~\ref{lem:cancel}, this
coefficient is zero unless \ts $M=\{(1,2),(3,4),\ldots,(2m-1,2m)\}$, in
which case it is \ts $1$. The unique compatible diagram with this top link
has \ts $m$ \ts nested bottom cups by Lemma~\ref{lem:surv}, so it is \ts $D_m$.
Thus the sum equals \ts $Z_m(X)$.
\end{proof}

\smallskip
\begin{ex}\phantomsection\label{ex:classical-minor-expansions}
For brevity, write \ts $24$ \ts for \ts $\{2,4\}$, and similarly for
other index sets.  Proposition~\ref{prop:minor} gives
\[
 Z_2(X) \ = \ \det(X_{24,12}) \, \det(X_{13,34})
         \ - \ \det(X_{34,12}) \, \det(X_{12,34})\ts.
\]
\begin{multline*}
 Z_3(X) \ = \ \det(X_{246,123}) \, \det(X_{135,456})
    \ - \ \det(X_{256,123}) \, \det(X_{134,456})\\
 {}-\, \det(X_{346,123}) \, \det(X_{125,456})
    \ + \ \det(X_{356,123}) \, \det(X_{124,456})
    \ - \ 2\ts\det(X_{456,123}) \, \det(X_{123,456})\ts.
\end{multline*}
\end{ex}

\medskip

\section{Construction of the Ivanov-type matrix}
\label{sec:ivanov-construction}
We construct the matrix \ts $B$ \ts in Theorem~\ref{thm:intro-zigzag} in two
steps.  The fixed block \ts $C$ \ts restricts the row sets that contribute to
the expansion in Proposition~\ref{prop:minor}.  We choose the other block
\ts $W(A)$ \ts so that the surviving terms correspond to permutations.

\smallskip

\subsection{Construction of the fixed block \texorpdfstring{$C$}{C}}
Let \ts $A=(a_{ij})$ \ts be an \ts $N\times N$ \ts matrix and set \ts $m=2N(N+1)$.
Our goal is to construct a square matrix \ts $B:=B(A)$ \ts of order \ts $2m$ \ts such that
\[
 B \ = \ [\,W(A)\mid C\,]\ts,\qquad Z_m(B) \ = \ \per(A)\ts.
\]
Each block has \ts $m$ \ts columns.  We first construct the \ts $0/1$ \ts matrix
\ts $C$, which depends only on \ts $N$.

Define \ts $C$ \ts to be the \ts $2m\times m$ \ts block diagonal matrix whose \ts $N$ \ts diagonal
blocks are copies of the \ts $(4N+4)\times(2N+2)$ \ts matrix \ts $G$ \ts given by
\begin{matrixdisplay}
 G \ = \ \operatorname{diag}\!\left(1,\,\underbrace{C_0,\ldots,C_0}_{N\ \text{copies}},\,
        \begin{pmatrix}0\\1\\0\end{pmatrix}\right)\ts,
 \qquad
 C_0 \ = \ \begin{pmatrix}1&0\\0&1\\1&0\\0&1\end{pmatrix}\ts.
\end{matrixdisplay}
In the \ts $i$th copy of \ts $G$, label the first row \ts $H_i$.  We call the
four rows of the \ts $j$th copy of \ts $C_0$ \ts a \defn{switch quartet}
and denote them by \ts $S_{ij}$.  Label the last three rows
\ts $x_i,H'_i,y_i$, respectively.  The row order is
\begin{equation}\label{eq:roworder}
 H_i\ts,\quad S_{i1},\ \ldots,\ S_{iN}\ts,\quad x_i\ts,\quad H'_i\ts,\quad y_i\ts.
\end{equation}
The final column of this block has its only \ts $1$ \ts in row \ts $H'_i$, so
\ts $x_i$ \ts and \ts $y_i$ \ts are zero rows of \ts $C$.

\smallskip
\begin{ex}[$N=1$]
Here \ts $m=4$, and the single \ts $8\times4$ \ts block gives the entire matrix
\begin{matrixdisplay}
 C \ = \ \left(\begin{array}{c|cc|c}
 1&0&0&0\\ \hline
 0&1&0&0\\0&0&1&0\\0&1&0&0\\0&0&1&0\\ \hline
 0&0&0&0\\0&0&0&1\\0&0&0&0
 \end{array}\right)
 \quad
 \begin{array}{@{}l@{}}
 H_1\\
 S_{11}\text{, row }1\\S_{11}\text{, row }2\\
 S_{11}\text{, row }3\\S_{11}\text{, row }4\\
 x_1\\H'_1\\y_1\ts.
 \end{array}
\end{matrixdisplay}
\end{ex}

\smallskip
\begin{ex}[$N=2$]\label{ex:fixed-two}
Here \ts $m=12$. The \ts $24\times12$ \ts matrix \ts $C$ \ts has two identical
\ts $12\times6$ \ts diagonal blocks \ts $G$. Thus
\begin{matrixdisplay}
 C \ = \ \begin{pmatrix}G&0\\0&G\end{pmatrix}\ts,\qquad
 G \ = \ \left(\begin{array}{c|cc|cc|c}
 1&0&0&0&0&0\\ \hline
 0&1&0&0&0&0\\
 0&0&1&0&0&0\\
 0&1&0&0&0&0\\
 0&0&1&0&0&0\\ \hline
 0&0&0&1&0&0\\
 0&0&0&0&1&0\\
 0&0&0&1&0&0\\
 0&0&0&0&1&0\\ \hline
 0&0&0&0&0&0\\
 0&0&0&0&0&1\\
 0&0&0&0&0&0
 \end{array}\right)
 \quad
 \begin{array}{@{}l@{}}
 H_i\\
 S_{i1}\text{, row }1\\S_{i1}\text{, row }2\\
 S_{i1}\text{, row }3\\S_{i1}\text{, row }4\\
 S_{i2}\text{, row }1\\S_{i2}\text{, row }2\\
 S_{i2}\text{, row }3\\S_{i2}\text{, row }4\\
 x_i\\H'_i\\y_i\ts.
 \end{array}
\end{matrixdisplay}
For \ts $i=1$, the displayed block occupies rows \ts $1$ \ts through \ts $12$ \ts and
columns \ts $1$ \ts through \ts $6$ \ts of \ts $C$. For \ts $i=2$, it occupies rows \ts $13$ \ts
through \ts $24$ \ts and columns \ts $7$ \ts through \ts $12$.
\end{ex}

\smallskip

\subsection{Balanced row sets and quartet coefficients}
Let \ts $I\subseteq[2m]$ \ts have size \ts $m$.  For \ts $\det(C[\bar I,\cdot])$
to be nonzero, \ts $\bar I$ \ts must contain exactly one row supporting
each column of \ts $C$.  Thus it contains \ts $H_i,H'_i$ \ts in every group
and, in each quartet, one of rows \ts $1,3$ \ts and one of rows \ts $2,4$.
Since \ts $x_i$ \ts and \ts $y_i$ \ts are zero rows of \ts $C$,
neither belongs to \ts $\bar I$. The determinant \ts $\det(W(A)[I,\cdot])$ \ts
uses the complementary rows \ts $I=[2m]\setminus\bar I$, namely \ts $x_i,y_i$ \ts
from every group and the two rows of each quartet omitted from \ts $\bar I$.
We call \ts $I$ \ts \defn{balanced} if it contains all rows \ts $x_i,y_i$,
excludes all rows \ts $H_i,H'_i$, and contains exactly two rows from
each quartet.  For balanced \ts $I$, let
\ts $I_{ij}\subseteq[4]$ \ts be the selected positions in \ts $S_{ij}$.
Write \ts $ab$ \ts for a pattern \ts $\{a,b\}$ \ts with \ts $1\le a<b\le4$, and
\ts $\overline{ab}=[4]\setminus\{a,b\}$. Define the \defn{quartet coefficient} by
\begin{equation}\label{eq:quartetc}
 c(ab) \ := \ (-1)^{a+b} \, \left\lceil\frac a2\right\rceil
 \, \left(\left\lceil\frac b2\right\rceil-1\right)
 \, \det(C_0[\overline{ab},\cdot])\ts.
\end{equation}
The factors in \ts $c(ab)$ \ts give the contributions of a single quartet to
the sign, the weight \ts $\ell(I)$ \ts and the minor \ts $\det(C[\bar I,\cdot])$,
respectively, in~\eqref{eq:minor}.

\smallskip
\begin{lemma}\label{lem:quartet}
The six quartet coefficients are
\[
 c(14) \,=\, 1\ts,\qquad c(23) \,=\, -1\ts,\qquad c(34) \,=\, -2\ts,\qquad
 c(12) \,=\, c(13) \,=\, c(24) \,=\, 0\ts.
\]
\end{lemma}
\begin{proof}
For \ts $14$ \ts the sign is \ts $(-1)^{1+4}=-1$, the weight is
\ts $\lceil1/2\rceil\ts(\lceil4/2\rceil-1)=1$, and the complementary rows
\ts $2,3$ \ts of \ts $C_0$ \ts have determinant \ts $-1$. Hence \ts $c(14)=1$.
The remaining cases are similar.
\end{proof}

\smallskip
\begin{lemma}\label{lem:block}
For every \ts $2m\times m$ \ts matrix \ts $W$,
\begin{equation}\label{eq:block}
 Z_m\bigl([\,W\mid C\,]\bigr) \ = \ \sum_{I\ \mathrm{balanced}}
     \, \det(W[I,\cdot]) \, \prod_{i,j=1}^N \, c(I_{ij})\..
\end{equation}
\end{lemma}
\begin{proof}
Apply Proposition~\ref{prop:minor} to \ts $[\,W\mid C\,]$. Its two minors
are \ts $\det(W[I,\cdot])$ \ts and \ts $\det(C[\bar I,\cdot])$. By construction,
the latter vanishes unless \ts $I$ \ts is balanced. For balanced \ts $I$, the rows
of \ts $C[\bar I,\cdot]$ \ts retain the order in~\eqref{eq:roworder}. In each
group \ts $i=1,\ldots,N$, they are \ts $H_i$, then the two retained rows of
each quartet \ts $S_{i1},\ldots,S_{iN}$ \ts in their original order, and finally
\ts $H'_i$. The columns follow the same groups in the same order, with one
column for \ts $H_i$, two for each quartet, and one for \ts $H'_i$. Thus
\ts $C[\bar I,\cdot]$ \ts is block diagonal, with singleton blocks \ts $(1)$ \ts at
the two ends of each group. The first \ts $(1)$ \ts comes from row \ts $H_i$.
The last \ts $(1)$ \ts comes from row \ts $H'_i$, since deleting rows \ts $x_i$ \ts and \ts $y_i$ \ts
leaves only the middle entry of the column block \ts $(0,1,0)^{\mathsf T}$. Hence
\[
 \det(C[\bar I,\cdot]) \ = \ \prod_{i,j=1}^N \,
          \det\bigl(C_0\bigl[[4]\setminus I_{ij},\cdot\bigr]\bigr)\ts.
\]
Recall that the height \ts $h_p$ \ts at row \ts $p$ \ts is the number of unselected rows
strictly before \ts $p$ \ts minus the number of selected rows strictly before \ts $p$.
Each copy of \ts $G$ \ts contains equally many selected and unselected rows,
as does each quartet.  Since \ts $H_i\notin I$, the first row of the group
raises the height from \ts $0$ \ts to \ts $1$.  Each quartet preserves this height.
If \ts $I_{ij}=ab$, the heights at the selected rows are \ts $a$ \ts and \ts $b-2$, since
all \ts $a-1$ \ts preceding rows in the quartet are unselected, and exactly one
of the \ts $b-1$ \ts rows before \ts $b$ \ts is selected. By~\eqref{eq:weight}, their weight
factors are \ts $\lceil a/2\rceil$ \ts and \ts $\lceil b/2\rceil-1$. Their sign is
\ts $(-1)^{a+b}$ \ts since the same offset is added to \ts $a$ \ts and \ts $b$.

The height is still \ts $1$ \ts at \ts $x_i$. Selecting \ts $x_i$ \ts and skipping \ts $H'_i$ \ts
restores it to \ts $1$ \ts at \ts $y_i$. Both rows have even positions, so each
contributes \ts $1$ \ts to the sign and weight. By~\eqref{eq:quartetc}, the
quartet factors together with the determinants above give
\ts $\prod_{i,j=1}^N\ts c(I_{ij})$, proving~\eqref{eq:block}.
\end{proof}

\smallskip

\subsection{Construction of an Ivanov-type matrix}\label{sec:ivanov}
We now construct \ts $W=W(A)$, a variant of Ivanov's permanent
construction~\cite[Sec.~II]{Iva17}.

\smallskip\noindent\emph{Columns.}
There are \ts $N^2+N$ \ts nodes, one node \ts $(i,j)$ \ts for each entry of \ts $A$
and an extra node \ts $r_j$ \ts for each column \ts $j$ \ts of \ts $A$.
Assign to each node \ts $p$ \ts two consecutive columns \ts $U_p,V_p$ \ts of
\ts $W(A)$, in this order.  List the entry nodes in lexicographic order,
followed by \ts $r_1,\ldots,r_N$.  This gives all \ts $m$ \ts columns.

\smallskip\noindent\emph{Rows.}
Each of the following symbols denotes a whole row of length \ts $m$.
\begin{itemize}
\item The unit rows \ts $e^U_p$ \ts and \ts $e^V_p$ \ts have their \ts $1$ \ts in
columns \ts $U_p$ \ts and \ts $V_p$, respectively.
\item \ts $x_i=\sum_{j=1}^N\ts a_{ij}\ts e^U_{ij}$ \ts has entries
\ts $a_{i1},\ldots,a_{iN}$ \ts in columns \ts $U_{i1},\ldots,U_{iN}$ \ts and \ts $0$ \ts elsewhere.
\item \ts $y_i=\sum_{j=1}^N\ts e^V_{ij}$ \ts has a \ts $1$ \ts in each of
\ts $V_{i1},\ldots,V_{iN}$ \ts and \ts $0$ \ts elsewhere.
\item \ts $0$ \ts denotes the zero row.
\end{itemize}

\noindent\emph{Quartets.}
Use the row order in~\eqref{eq:roworder}. Both \ts $H_i$ \ts and \ts $H'_i$ \ts are zero
rows of \ts $W(A)$. From top to bottom the four rows of \ts $S_{ij}$ \ts are
\[
 e^U_{ij}\ts,\quad e^V_{r_j}\ts,\quad e^U_{r_j}\ts,\quad e^V_{ij}\ts.
\]

See Example~\ref{ex:ivanov-two} for the matrix \ts $W(A)$ \ts when \ts $N=2$.

\smallskip

\subsection{Reduction from the permanent}
We evaluate the minors in~\eqref{eq:block} by row operations.
The positions of the quartets of pattern \ts $23$ \ts determine a permutation.

\smallskip
\begin{lemma}\label{lem:permanent}
For the matrix \ts $W(A)$ \ts constructed above,
\[
 \sum_{I\ \mathrm{balanced}} \, \det(W(A)[I,\cdot]) \,
     \prod_{i,j=1}^N \, c(I_{ij}) \ = \ \per(A)\ts.
\]
\end{lemma}
\begin{proof}
Consider a nonzero summand in~\eqref{eq:block} for \ts $W=W(A)$.
By Lemma~\ref{lem:quartet}, only the patterns \ts $14$, \ts $23$ \ts and
\ts $34$ \ts can occur.  For each \ts $j$, at least one quartet \ts $S_{ij}$
\ts has pattern \ts $23$, since otherwise column \ts $V_{r_j}$ \ts of
\ts $W(A)[I,\cdot]$ \ts is zero.  A second \ts $23$ \ts or a \ts $34$ \ts
in the same column of the array would repeat the row \ts $e^U_{r_j}$.
Thus each column has exactly one \ts $23$ \ts and all other quartets
have pattern \ts $14$.

If row \ts $i$ \ts of the array had no \ts $23$, then \ts $x_i$ \ts
would be a linear combination of the selected rows \ts $e^U_{i1},\ldots,e^U_{iN}$.
Thus the \ts $N$ \ts quartets of pattern \ts $23$ \ts lie in distinct rows.
They are \ts $S_{i,\pi(i)}$, \ts $i\in[N]$, for some \ts $\pi\in S_N$.

Conversely, fix \ts $\pi\in S_N$ \ts and choose pattern \ts $23$ \ts at
\ts $(i,\pi(i))$ \ts and \ts $14$ \ts elsewhere.  Subtracting multiples of
the selected unit rows from \ts $x_i$ \ts and \ts $y_i$ \ts leaves
\ts $a_{i,\pi(i)}\ts e^U_{i,\pi(i)}$ \ts and \ts $e^V_{i,\pi(i)}$, respectively.
The selected rows occur in pairs, two from each quartet and
\ts $x_i,y_i$ \ts from each group, since \ts $H'_i$ \ts is omitted.  Permuting whole pairs of columns preserves
the sign.  Exactly the \ts $N$ \ts pairs of pattern \ts $23$ \ts are reversed.
Hence
\[
 \det(W(A)[I,\cdot]) \ = \ (-1)^N \, \prod_{i=1}^N \, a_{i,\pi(i)}\ts.
\]
Since \ts $c(23)=-1$ \ts and \ts $c(14)=1$, the quartet coefficients
cancel the sign.  Summing over \ts $\pi\in S_N$ \ts gives \ts $\per(A)$.
\end{proof}

Examples~\ref{ex:boxed-two} and~\ref{ex:boxed-three} in
Appendix~\ref{app:examples} illustrate the proof for \ts $N=2,3$.

\smallskip

\subsection{Proof of Theorem~\ref{thm:intro-zigzag}}
Take \ts $m=2N(N+1)$ \ts and \ts $B=[\,W(A)\mid C\,]$. Lemmas~\ref{lem:block}
and~\ref{lem:permanent} give \ts $Z_m(B)=\per(A)$.
The block construction fills the \ts $2m\times2m$ \ts matrix \ts $B$ \ts in polynomial
time using only \ts $0$, \ts $1$ \ts and entries of \ts $A$.  Thus a \ts $0/1$ \ts input \ts $A$
gives a \ts $0/1$ \ts matrix \ts $B$. Since computing the permanent of a \ts $0/1$ \ts
matrix is \ts $\sharpP$-complete by Valiant's theorem~\cite[Thm~1]{Val79},
the reduction proves \ts $\sharpP$-hardness.\qed

\medskip

\section{Immanants with few short arcs}
\label{sec:short-arcs}
To prove Theorem~\ref{thm:short-arcs}, we first express a determinant
as a sum of TL immanants with polynomial coefficients.

\smallskip

\subsection{A determinantal identity}
\begin{figure}[H]
\centering
\begin{tikzpicture}[x=.84cm,y=.67cm,line width=.65pt,
  shortarc/.style={draw=orange!72!red!85!black,line width=1.35pt}]
  \begin{scope}
    \draw[shortarc] (0,2.25) arc[start angle=180,end angle=360,x radius=.5,y radius=.34];
    \draw[shortarc] (0,0) arc[start angle=180,end angle=0,x radius=.5,y radius=.34];
    \draw[shortarc] (2,0)--(2,2.25);
  \end{scope}
  \begin{scope}[shift={(4.1,0)}]
    \draw[shortarc] (0,0)--(0,2.25);
    \draw (1,2.25) arc[start angle=180,end angle=360,x radius=1.5,y radius=.80];
    \draw[shortarc] (2,2.25) arc[start angle=180,end angle=360,x radius=.5,y radius=.34];
    \draw (1,0) arc[start angle=180,end angle=0,x radius=1.5,y radius=.80];
    \draw[shortarc] (2,0) arc[start angle=180,end angle=0,x radius=.5,y radius=.34];
  \end{scope}
  \begin{scope}[shift={(10.2,0)}]
    \draw (0,2.25) arc[start angle=180,end angle=360,x radius=2.5,y radius=1.12];
    \draw (1,2.25) arc[start angle=180,end angle=360,x radius=1.5,y radius=.73];
    \draw[shortarc] (2,2.25) arc[start angle=180,end angle=360,x radius=.5,y radius=.34];
    \draw[shortarc] (0,0) arc[start angle=180,end angle=0,x radius=.5,y radius=.34];
    \draw (2,0) arc[start angle=180,end angle=0,x radius=1.5,y radius=.73];
    \draw[shortarc] (3,0) arc[start angle=180,end angle=0,x radius=.5,y radius=.34];
  \end{scope}
  \foreach \size/\offset in {3/0,5/4.1,6/10.2}{
    \begin{scope}[shift={(\offset,0)}]
      \foreach \i in {1,...,\size}{
        \fill ({\i-1},2.25) circle[radius=1.15pt] ({\i-1},0) circle[radius=1.15pt];
        \node[above=1pt,inner sep=1pt,font=\scriptsize] at ({\i-1},2.25) {$\i$};
        \node[below=1pt,inner sep=1pt,font=\scriptsize] at ({\i-1},0)
          {$\number\numexpr 2*\size+1-\i\relax$};
      }
      \node[font=\small] at ({(\size-1)/2},-.90) {$n=\size$};
    \end{scope}
  }
\end{tikzpicture}
\caption{Three diagrams with exactly three short arcs, highlighted in orange.}
\label{fig:three-short-arcs}
\end{figure}
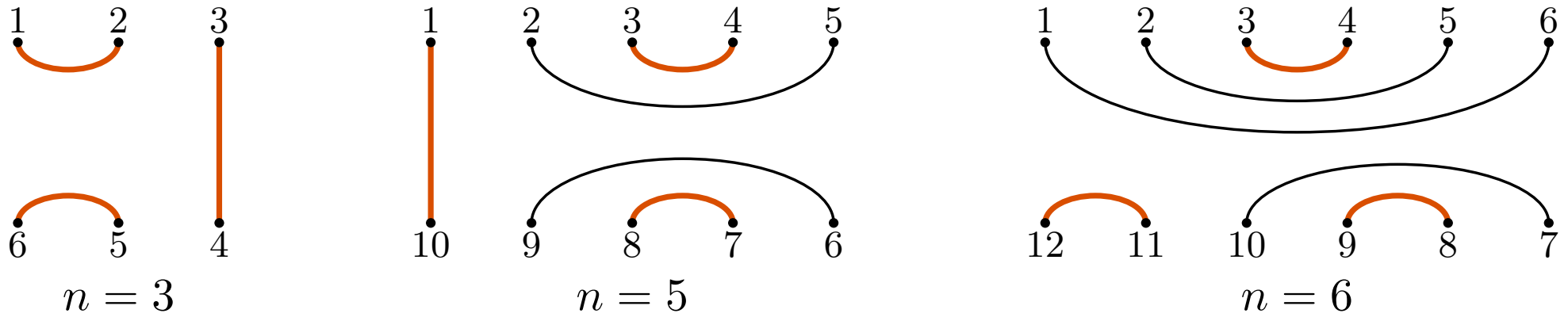

A \defn{short arc} joins two consecutive vertices in the cyclic boundary
order \ts $1,2,\ldots,2n,1$~\cite[Sec.~1]{Fra23}. In particular, a through-strand
joining \ts $1$ \ts to \ts $2n$ \ts or \ts $n$ \ts to \ts $n+1$ \ts is a short arc. The diagram \ts $D_m$ \ts has
\ts $m+1$ \ts short arcs. Figure~\ref{fig:three-short-arcs} shows three diagrams
with exactly three short arcs.

Assign a variable \ts $z_p$ \ts to each
boundary vertex \ts $p$.  Every strand joins an even vertex to an odd
one, since the vertices between them are matched among themselves.
For \ts $\tau\in\cB_n$, let
\[
 P_\tau(z) \ = \ \prod_{(a,b)\ts\in\ts\tau} \, (z_a-z_b)\ts,
\]
where \ts $a$ \ts is the even endpoint of each strand.

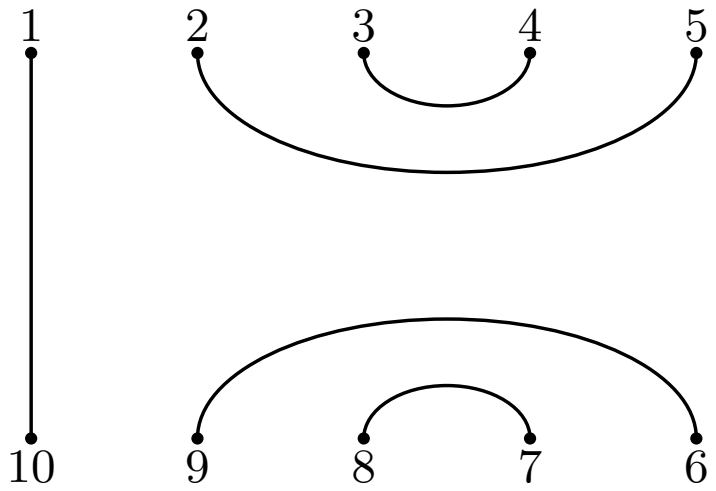
\begin{figure}[H]
\centering
\begin{tikzpicture}[x=1.1cm,y=1cm,line width=.65pt]
  \draw (0,0)--(0,2.55);
  \draw (1,2.55) arc[start angle=180,end angle=360,x radius=1.5,y radius=.79];
  \draw (2,2.55) arc[start angle=180,end angle=360,x radius=.5,y radius=.35];
  \draw (1,0) arc[start angle=180,end angle=0,x radius=1.5,y radius=.79];
  \draw (2,0) arc[start angle=180,end angle=0,x radius=.5,y radius=.35];
  \foreach \x/\topvertex/\bottomvertex in {0/1/10,1/2/9,2/3/8,3/4/7,4/5/6}{
    \fill (\x,2.55) circle[radius=1.15pt] (\x,0) circle[radius=1.15pt];
    \node[above=1pt,inner sep=1pt,font=\scriptsize] at (\x,2.55) {$\topvertex$};
    \node[below=1pt,inner sep=1pt,font=\scriptsize] at (\x,0) {$\bottomvertex$};
  }
\end{tikzpicture}

\smallskip
$\displaystyle P_\tau(z) \ = \ (z_{10}-z_1)\,(z_2-z_5)\,(z_4-z_3)\,(z_6-z_9)\,(z_8-z_7)\ts.$
\caption{The five factors of $P_\tau(z)$ for the $n=5$ diagram in
Figure~\ref{fig:three-short-arcs}.}
\label{fig:five-strand-polynomial}
\end{figure}

\smallskip
\begin{lemma}[Determinant identity]\label{lem:boundary-determinant}
For every \ts $n\times n$ \ts matrix \ts $X=(x_{ij})$,
\begin{equation}\label{eq:short-arc-det}
 (-1)^{\binom{n+1}{2}} \, \det\!\bigl((z_i-z_{2n+1-j})\ts x_{ij}\bigr)_{i,j=1}^n
 \ = \ \sum_{\tau\ts\in\ts\cB_n} \, \Imm_\tau(X) \, P_\tau(z)\ts.
\end{equation}
\end{lemma}

\begin{proof}
Write \ts $j'=2n+1-j$ \ts and set \ts $z_p=(-1)^p\ts w_p$.
Factoring \ts $(-1)^i$ \ts out of row \ts $i$ \ts cancels the sign in
front of the determinant.  Since \ts $z_a-z_b=w_a+w_b$ \ts on each
strand, it suffices to prove
\[
 \det\!\bigl((w_i+(-1)^{i+j}\ts w_{j'})\ts x_{ij}\bigr)_{i,j=1}^n
 \ = \ \sum_{\tau\ts\in\ts\cB_n} \, \Imm_\tau(X) \, \prod_{(a,b)\ts\in\ts\tau} \, (w_a+w_b)\ts.
\]
Both sides are multilinear and homogeneous of degree \ts $n$.
Every \ts $n$-subset of \ts $[2n]$ \ts is of the form
\ts $S\ts=\ts K(I,J)\ts=\ts I\cup\{j'\ts:\ts j\in\bar J\}$, where \ts $|I|=|J|$.
Compare the coefficients of \ts $\prod_{p\in S}\ts w_p$.

On the left, the rows in \ts $I$ \ts must use the columns in \ts $J$.
The sign \ts $(-1)^{\Sigma(\bar I)+\Sigma(\bar J)}$ \ts from the remaining
rows cancels the sign \ts $(-1)^{\Sigma(I)+\Sigma(J)}$ \ts in the Laplace
expansion.  Thus the coefficient is \ts $\det(X_{I,J})\,\det(X_{\bar I,\bar J})$.
On the right, a diagram contributes if and only if it is compatible
with \ts $(I,J)$.  The result now follows from~\eqref{eq:rs}.
\end{proof}

\smallskip

\subsection{Reduction to a linear system}
Fix \ts $\k\in\cB_n$ \ts with \ts $d$ \ts short arcs, where \ts $n\ge2$.
Then \ts $d\ge2$, since a strand which is not short has a short arc on each side.
Cut the boundary between the endpoints of each short arc of \ts $\k$.
Number the resulting intervals \ts $1,\ldots,d$ \ts in cyclic order,
starting at any cut.  These are the color sets of Fraser~\cite[Sec.~1]{Fra23}.

\begin{figure}[H]
\centering
\begin{tikzpicture}[x=.99cm,y=1cm,line width=.65pt,
  boundary/.style={line width=.9pt,rounded corners=3.5pt},
  shortarc/.style={draw=orange!72!red!85!black,line width=1.35pt},
  cut/.style={->,>=stealth,line width=.65pt},
  cutlabel/.style={font=\scriptsize,inner sep=1.5pt}]
  \definecolor{firstinterval}{RGB}{0,94,153}
  \definecolor{secondinterval}{RGB}{155,66,10}
  \definecolor{thirdinterval}{RGB}{0,110,92}
  \definecolor{fourthinterval}{RGB}{109,68,147}
  \foreach \panel/\offset/\diagramlabel in {0/0/\k,1/6.25/\tau}{
    \begin{scope}[shift={(\offset,0)}]
      \ifnum\panel=1\relax
        \tikzset{shortarc/.style={draw=black}}
      \fi
      % The cuts of kappa determine the same four color sets in both panels.
      \draw[boundary,firstinterval]  (-.52,1.24)--(-.52,2.63)--(2.33,2.63);
      \draw[boundary,secondinterval] (2.67,2.63)--(4.52,2.63)--(4.52,-.43)--(3.67,-.43);
      \draw[boundary,thirdinterval]  (3.33,-.43)--(1.67,-.43);
      \draw[boundary,fourthinterval] (1.33,-.43)--(-.52,-.43)--(-.52,.96);
      \node[firstinterval]  at (1,2.89) {$u_1$};
      \node[secondinterval] at (3.62,2.89) {$u_2$};
      \node[thirdinterval]  at (2.50,-.70) {$u_3$};
      \node[fourthinterval] at (.50,-.70) {$u_4$};
      % Common strands (2,5), (3,4), and (8,9).
      \draw (1,2.2) arc[start angle=180,end angle=360,x radius=1.5,y radius=.72];
      \draw[shortarc] (2,2.2) arc[start angle=180,end angle=360,x radius=.5,y radius=.32];
      \draw[shortarc] (1,0) arc[start angle=180,end angle=0,x radius=.5,y radius=.34];
      \ifnum\panel=0\relax
        % Short arcs (1,10) and (6,7).
        \draw[shortarc] (0,0)--(0,2.2);
        \draw[shortarc] (3,0) arc[start angle=180,end angle=0,x radius=.5,y radius=.34];
        \draw[cut] (-1.12,1.1) node[left,cutlabel] {cut} -- (-.32,1.1);
        \draw[cut] (2.50,2.81) node[above,cutlabel] {cut} -- (2.50,2.2);
        \draw[cut] (1.50,-.61) node[below,cutlabel] {cut} -- (1.50,0);
        \draw[cut] (3.50,-.61) node[below,cutlabel] {cut} -- (3.50,0);
      \else
        % Long strands (1,6) and (7,10).
        \draw (0,2.2) .. controls (0,1.00) and (4,1.20) .. (4,0);
        \draw (0,0) arc[start angle=180,end angle=0,x radius=1.5,y radius=.72];
      \fi
      \foreach \x/\topvertex/\bottomvertex in {0/1/10,1/2/9,2/3/8,3/4/7,4/5/6}{
        \fill[black] (\x,2.2) circle[radius=1.35pt] (\x,0) circle[radius=1.35pt];
        \node[above=2pt,inner sep=1pt,font=\scriptsize] at (\x,2.2) {$\topvertex$};
        \node[below=2pt,inner sep=1pt,font=\scriptsize] at (\x,0) {$\bottomvertex$};
      }
      \node at (2,-1.22) {$\diagramlabel$};
    \end{scope}
  }
\end{tikzpicture}
\caption{The four short arcs of $\k$ determine the color sets
$\{1,2,3\}$, $\{4,5,6\}$, $\{7,8\}$, and $\{9,10\}$.
For the diagram $\tau$ on the right, $P_\tau(\mathbf{u})=(u_2-u_1)^3\,(u_4-u_3)^2$.}
\label{fig:fraser-color-sets}
\end{figure}
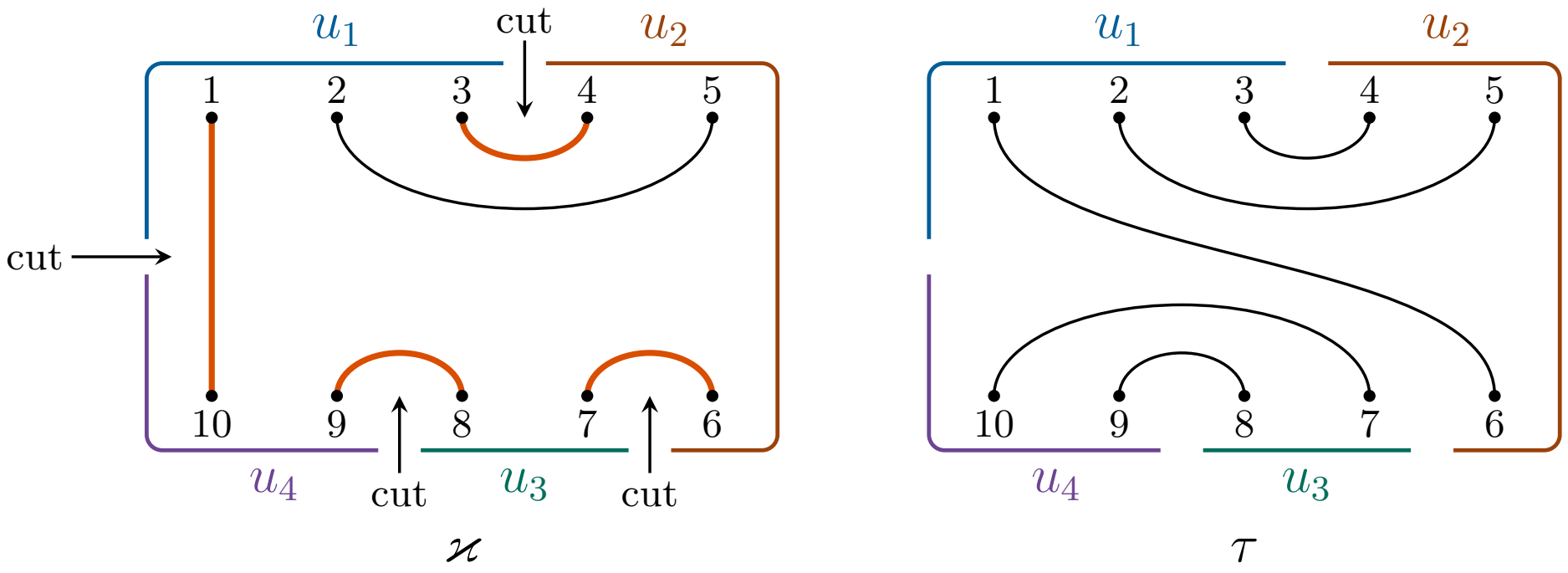

Let \ts $c_i$ \ts be the length of interval \ts $i$.  Set \ts $z_p=u_i$ \ts
for every vertex \ts $p$ \ts in this interval.  Write \ts $P_\tau(\mathbf u)$
\ts for the resulting polynomial (see Figure~\ref{fig:fraser-color-sets}).

Let \ts $\cA_\k$ \ts be the set of diagrams \ts $\tau$ \ts with
\ts $P_\tau(\mathbf u)\ne0$, i.e., those with no strand joining two
vertices of the same interval.  Note that \ts $\k\in\cA_\k$.
Indeed, an innermost strand in such an interval would be a short arc,
contrary to the choice of cuts.

For \ts $d=2$, noncrossing forces a unique matching between the two
intervals.  Since \ts $P_\k(1,0)=\pm1$, taking \ts $(u_1,u_2)=(1,0)$
\ts in~\eqref{eq:short-arc-det} gives \ts $\Imm_\k(X)$ \ts up to sign.

Suppose now that \ts $d\ge3$.  In~\eqref{eq:short-arc-det}, take the
coefficient of \ts $u_1^{c_1}$ \ts and set \ts $u_{d-1}=1$, \ts $u_d=0$.
Write \ts $F_X$ \ts for the resulting left-hand side and let
\[
 Q_\tau(u_2,\ldots,u_{d-2}) \ := \ \left.\bigl[u_1^{c_1}\bigr]
 \, P_\tau(\mathbf u)\right|_{u_{d-1}=1,\,u_d=0}\ts.
\]
For example, in Figure~\ref{fig:fraser-color-sets} we have
\ts $Q_\k=u_2-1$ \ts and \ts $Q_\tau=-1$.

Up to sign, \ts $F_X$ \ts is again a determinant.  Indeed, every nonzero
term uses each vertex exactly once, so exactly \ts $c_1$ \ts factors
involve \ts $u_1$.  Thus we need only replace \ts $u_1-u_j$ \ts by \ts $1$
\ts and \ts $u_j-u_1$ \ts by \ts $-1$ \ts for \ts $j\ne1$, leaving zeros unchanged.

\smallskip
\begin{lemma}[Leading monomials]\label{lem:interval-openings}
The polynomials \ts $Q_\tau$, \ts $\tau\in\cA_\k$, have distinct leading
monomials in lexicographic order \ts $u_2>\cdots>u_{d-2}$.
Let \ts $M \ts:=\ts (n+1)^{d-3}$.  Then \ts $|\cA_\k|\le M$ \ts and we can list
the diagrams in \ts $\cA_\k$ \ts in \ts $O(nM\log n)$ \ts bit operations.
\end{lemma}

\begin{proof}
Traverse the intervals in order.  Call the first endpoint of each
strand an \emph{opening} and the second a \emph{closing}.  Let \ts $a_i$
\ts count the openings in interval \ts $i$.  A strand opening in
interval \ts $i$ \ts gives a factor \ts $\pm1$ \ts in \ts $Q_\tau$
\ts if \ts $i=1$ \ts or \ts $i=d-1$, and a factor with leading term
\ts $\pm u_i$ \ts otherwise.  Thus the leading monomial
\ts $\prod_{i=2}^{d-2}\ts u_i^{a_i}$ \ts determines all \ts $a_i$, since
\[
 a_1 \,=\, c_1\ts,\qquad a_d \,=\, 0\ts,\qquad
 a_{d-1} \,=\, n \ts-\ts c_1 \ts-\ts \sum_{i=2}^{d-2} \, a_i\ts.
\]

By noncrossing, each closing is paired with the last unmatched opening.
Thus all closings precede all openings in each interval, since no strand
lies within it.

This recovers \ts $\tau$.  Try all \ts $M$ \ts tuples
\ts $(a_2,\ldots,a_{d-2})\in\{0,\ldots,n\}^{d-3}$.
Discard a tuple if some \ts $a_i\notin[0,c_i]$ \ts or a closing has
no available opening.  With a stack of unmatched openings, each tuple
takes \ts $O(n)$ \ts operations on \ts $O(\log n)$-bit labels.
\end{proof}

\smallskip
\begin{lemma}[Recovery from determinant evaluations]\label{lem:short-arc-evaluations}
For \ts $X\in\qqq^{n\times n}$, the system
\[
 \sum_{\tau\ts\in\ts\cA_\k} \, Q_\tau(\mathbf v) \, y_\tau
 \ = \ F_X(\mathbf v)\ts,\qquad
 \mathbf v \,\in\, \{0,\ldots,n\}^{d-3}\ts,
\]
has the unique solution \ts $y_\tau=\Imm_\tau(X)$, \ts $\tau\in\cA_\k$.
\end{lemma}

\begin{proof}
The immanants satisfy these equations by~\eqref{eq:short-arc-det}.
Any linear combination of the \ts $Q_\tau$ \ts has degree at most \ts $n$
\ts in each variable.  If it vanishes on the grid, it vanishes identically
by interpolation in one variable at a time.  Since the leading monomials
are distinct by Lemma~\ref{lem:interval-openings}, the columns are linearly
independent.  For \ts $d=3$, the grid consists of the empty tuple and
\ts $\cA_\k=\{\k\}$.
\end{proof}

\smallskip
\begin{proof}[Proof of Theorem~\ref{thm:short-arcs}]
For \ts $n=1$, we have \ts $\Imm_\k(X)=x_{11}$.  Let \ts $n\ge2$ \ts
and let \ts $D$ \ts be the product of the denominators in \ts $X$.
Then \ts $D$ \ts and the entries of \ts $Y:=DX$ \ts have \ts $O(L)$ \ts bits.

For \ts $Y$, Lemmas~\ref{lem:interval-openings}
and~\ref{lem:short-arc-evaluations} give \ts $M$ \ts equations in at most
\ts $M$ \ts unknowns.  For \ts $d=2$, take \ts $M=1$ \ts as above.
Each coefficient is a product of \ts $n$ \ts integers in \ts $[-n,n]$.
By Hadamard's inequality, each determinant on the right has
\ts $O(nL)$ \ts bits.

We use Bareiss's fraction-free elimination~\cite{Bar68} to compute the
determinants and solve the system.  The entries obtained by forward
elimination are signed minors, so their bit lengths are polynomial in
\ts $M$ \ts and \ts $L$ \ts by the same inequality.  Since \ts $M\le n^{2d}$, we obtain
\ts $\Imm_\k(X)=\Imm_\k(Y)/D^n$ \ts in \ts $n^{O(d)}\,L^{O(1)}$ \ts bit operations.
\end{proof}

\medskip

\section{Final remarks and open problems}\label{sec:final-remarks}

\smallskip

\subsection{Computing the determinant}\label{ss:finrem-det}
Edmonds~\cite[Sec.~7]{Edm67} showed that the determinant of an integer
matrix can be computed in polynomial time.  Strassen's result~\cite{Str73}
implies that the determinant has polynomial-size division-free circuits.
Mahajan and Vinay~\cite{MV97} gave a combinatorial algorithm using
\ts $O(n^4)$ \ts ring operations and no divisions.  We used their
approach in~\cite[Thm~1.1]{PS26} to construct a polynomial-size algebraic
branching program for the quantum determinant of a \ts $q$-right-quantum matrix.

Recently, Villard~\cite{Vil26} showed that over any commutative ring
the determinant can be computed without divisions in \ts $O(n^\omega)$
\ts ring operations, for every feasible matrix multiplication exponent
\ts $\omega>2$.  Combined with OpenAI's recent bound on the matrix
multiplication exponent, this gives \ts $O(n^{9/4+\varepsilon})$ \ts arithmetic
operations over every field, for every \ts $\varepsilon>0$.
See~\cite{Shp26} for details.

\smallskip

\subsection{Computing the permanent}\label{ss:finrem-per}
Ryser's inclusion--exclusion formula~\cite{Rys63} gives an algorithm
for computing the permanent of an \ts $n\times n$ \ts matrix over any
commutative ring in \ts $O(n2^n)$ \ts ring operations.  Over sixty years
later, Curticapean~\cite[Thm~1.1]{Cur26} resolved a problem of Knuth
by reducing this bound to \ts $O^*((2-\varepsilon)^n)$, where
\ts $\varepsilon=10^{-40}$ \ts and \ts $O^*$ \ts suppresses polynomial factors
in \ts $n$.  Yao, Wang and Liu~\cite[Thm~1]{YWL26} further improved the
bound to \ts $O(1.9845^n)$.  Both algorithms use the classical \emph{Binet--Minc
identity} and give algebraic branching programs of the respective sizes.

\smallskip

\subsection{Complexity of classical immanants}\label{ss:finrem-imm}
We refer to~\cite{GJ92} for an accessible introduction to immanants
and their applications in algebraic combinatorics.  Recall that the
trivial and sign characters give the permanent and determinant,
respectively.  For the complexity of classical immanants, see
\cite{Bar90} for an early result, \cite[$\S$7]{Bur00} for a survey
and~\cite{Cur21,MR26} for recent advances.

For a polynomial-time constructible family of partitions
\ts $\lambda^{(n)}\vdash n$, consider the number of boxes outside
the first column.  If this number is \ts $O(1)$, the corresponding
immanants can be evaluated in polynomial time.  If it is
\ts $\Omega(n^\varepsilon)$ \ts for some \ts $\varepsilon>0$,
evaluation is \ts $\sharpP$-hard~\cite[Thm~1]{Cur21}.

\smallskip

\subsection{A family with logarithmically many short arcs}\label{ss:log-arcs}

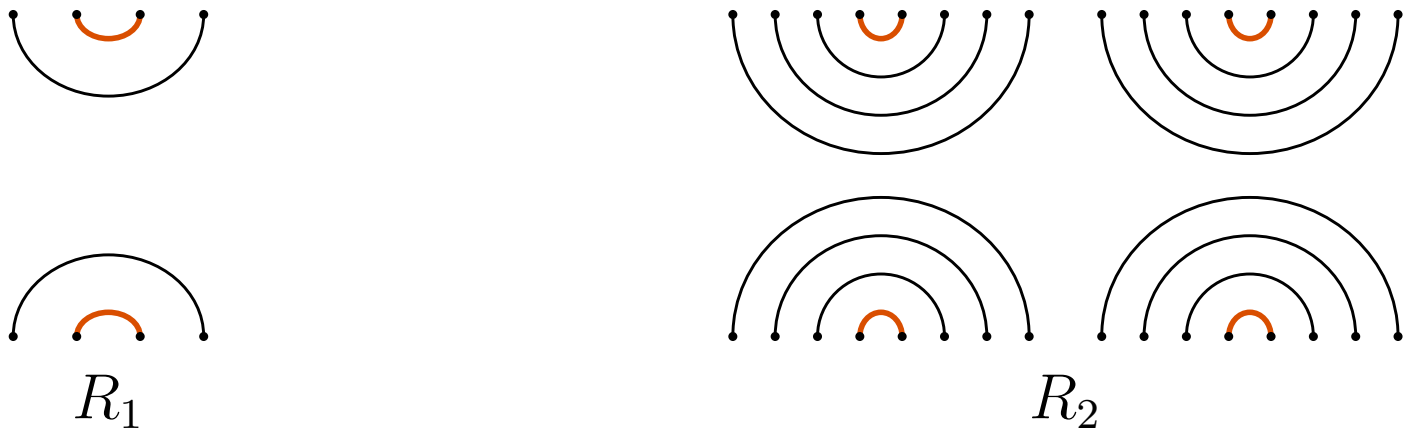
\begin{figure}[H]
\centering
\begin{tikzpicture}[x=1cm,y=1cm,line width=.55pt,
  shortarc/.style={draw=orange!72!red!85!black,line width=1.05pt}]
  % Each block uses exactly 2^(r+1) vertices on each of the two rows.
  \foreach \numblocks/\depth/\dx/\blockgap/\offset in
    {1/2/.42/.20/0,2/4/.28/.20/4.76}{
    \begin{scope}[xshift=\offset cm]
      \pgfmathtruncatemacro{\lastblock}{\numblocks-1}
      \pgfmathtruncatemacro{\lastcup}{\depth-1}
      \pgfmathtruncatemacro{\lastvertex}{2*\depth-1}
      \foreach \block in {0,...,\lastblock}{
        \pgfmathsetmacro{\startx}{\block*(2*\depth*\dx+\blockgap)}
        \foreach \cupindex in {0,...,\lastcup}{
          \pgfmathsetmacro{\leftx}{\startx+\cupindex*\dx}
          \pgfmathsetmacro{\rx}{(\depth-\cupindex-.5)*\dx}
          \pgfmathsetmacro{\ry}{.16+(min(.92,.27*\depth)-.16)*(\lastcup-\cupindex)/\lastcup}
          \ifnum\cupindex=\lastcup\relax
            \tikzset{cupstyle/.style={shortarc}}
          \else
            \tikzset{cupstyle/.style={}}
          \fi
          \draw[cupstyle] (\leftx,2.13)
            arc[start angle=180,end angle=360,x radius=\rx cm,y radius=\ry cm];
          \draw[cupstyle] (\leftx,0)
            arc[start angle=180,end angle=0,x radius=\rx cm,y radius=\ry cm];
        }
        \foreach \v in {0,...,\lastvertex}{
          \pgfmathsetmacro{\vx}{\startx+\v*\dx}
          \fill (\vx,2.13) circle[radius=.85pt] (\vx,0) circle[radius=.85pt];
        }
      }
      \node[below=3pt] at
        ({((2*\depth*\numblocks-1)*\dx+\lastblock*\blockgap)/2},0) {$R_{\numblocks}$};
    \end{scope}
  }
\end{tikzpicture}
\caption{The diagrams $R_1$ and $R_2$ have $4$ and $16$ vertices per row,
respectively.  The short arcs are shown in orange.}
\label{fig:nested-block-family}
\end{figure}

Let \ts $r\ge1$ \ts and \ts $n=r\ts 2^{r+1}$.  In each row, divide the
\ts $n$ \ts vertices into \ts $r$ \ts consecutive blocks of size \ts $2^{r+1}$.
Match the vertices in each block by nested cups, as in
Figure~\ref{fig:nested-block-family}.  Only the innermost cup in each
block is short, so the resulting diagram \ts $R_r$ \ts has
\ts $2r=\Theta(\log n)$ \ts short arcs.

\smallskip
\begin{question}
Can \ts $\Imm_{R_r}(X)$ \ts be computed in polynomial time on \ts $0/1$ \ts matrices?
\end{question}

For \ts $r\ge2$, the system in Lemma~\ref{lem:short-arc-evaluations}
has \ts $(n+1)^{2r-3}$ \ts equations.  Since \ts $r=O(\log n)$,
Theorem~\ref{thm:short-arcs} gives a quasipolynomial-time algorithm
for this family.

\vskip.5cm

{\small
\subsection*{Acknowledgements}
We are grateful to Pasha Pylyavskyy whose question led to this paper, 
and to Hong Chen, Colleen Robichaux and Sylvester Zhang 
for interesting discussions and helpful remarks.

\vskip.5cm

\subsection*{Use of AI}
During the preparation of this manuscript, the authors used various 
models of Claude to explore the subject and compute large examples.  
We also used it to make figures and proof check the examples.
Additionally, we used various models of ChatGPT for historical
background and references.  All AI-generated suggestions were
reviewed and, where appropriate, modified before inclusion in
the manuscript.  At the end, all results are largely rewritten
and fully checked by the authors.  
}

\vskip1.1cm

%%%%%%%%%%%%%%%%%%%%%%%%%%%%%%%%%%%%%%%%%%%%%%%%%%%%%%%%%%%%%%%%%%%%%%%%

\newpage

\appendix

\medskip

\section{Examples of the Ivanov-type construction}\label{app:examples}
\noindent
\begin{minipage}{\textwidth}
We illustrate the construction of \ts $W(A)$ \ts and the proof of
Lemma~\ref{lem:permanent} for \ts $N=2,3$.

\smallskip
\begin{ex}\label{ex:ivanov-two}
Let \ts $N=2$, so \ts $m=12$. Order the nodes as
\ts $(1,1),(1,2),(2,1),(2,2),r_1,r_2$.
The first group of rows is \ts $H_1,S_{11},S_{12},x_1,H'_1,y_1$ \ts and the
second is \ts $H_2,S_{21},S_{22},x_2,H'_2,y_2$. The resulting
\ts $24\times12$ \ts matrix \ts $W(A)$ \ts is displayed below. Dots denote zeros.
\ZMexampleMatrix{2}{0}
\end{ex}
\end{minipage}
\par

\smallskip
\noindent
\begin{minipage}{\textwidth}
\smallskip
\begin{ex}\label{ex:boxed-two}
Take \ts $N=2$ \ts and let \ts $\pi(1)=2$, \ts $\pi(2)=1$. The matrix \ts $W(A)$ \ts is shown
again, with the selected entries boxed.
\ZMexampleMatrix{2}{1}
\noindent The quartets \ts $S_{12}$ \ts and \ts $S_{21}$ \ts have pattern \ts $23$.
The two pairs of columns occur in reverse order,
\ts $V_{r_2},U_{r_2}$ \ts and \ts $V_{r_1},U_{r_1}$, respectively.
The other two quartets have pattern \ts $14$.  The boxed entries give
\ts $a_{12}\ts a_{21}$.  The identity permutation gives \ts $a_{11}\ts a_{22}$.
\end{ex}
\end{minipage}
\par

\smallskip
\noindent
\begin{minipage}{\textwidth}
\smallskip
\begin{ex}\label{ex:boxed-three}
Let \ts $N=3$, so \ts $m=24$ \ts and \ts $W(A)$ \ts is a \ts $48\times24$ \ts matrix.
Order the nodes as \ts $(1,1),(1,2),\ldots,(3,3),r_1,r_2,r_3$, with the
entry nodes in lexicographic order.  Take \ts $\pi\in S_3$ \ts with \ts $\pi(1)=2$, \ts $\pi(2)=3$ \ts and \ts $\pi(3)=1$.

\ZMexampleMatrix{3}{1}
\noindent The quartets \ts $S_{12},S_{23},S_{31}$ \ts have pattern \ts $23$.
The three reversals give the sign \ts $-1$, canceled by
\ts $c(23)^3=-1$.  Thus the boxed entries contribute
\ts $a_{12}\ts a_{23}\ts a_{31}$.
\end{ex}
\end{minipage}
\par

\vskip.5cm


{\footnotesize

\begin{thebibliography}{abcdefgh}

\bibitem[Bar68]{Bar68}
Erwin~H.~Bareiss,
Sylvester's identity and multistep integer-preserving Gaussian elimination,
\emph{Math.\ Comp.} \textbf{22} (1968), 565--578.

\bibitem[Bar90]{Bar90}
Alexander~Barvinok,
Complexity of computation of immanants, and representations of the general linear group,
\emph{Funct.\ Anal.\ Appl.} \textbf{24} (1990), no.~2, 144--145.


\bibitem[B\"ur00]{Bur00}
Peter~B\"urgisser,
\emph{Completeness and reduction in algebraic complexity theory},
Springer, Berlin, 2000, 168~pp.

\bibitem[B\"ur26]{Bur26}
Peter~B\"urgisser,
Completeness classes in algebraic complexity theory,
to appear in \emph{Foundations of Computation and Machine Learning:
The Work of Leslie Valiant}, %Turing Award series,
ACM, 2026, 377--452.

\bibitem[CCPS26]{CCPS26}
Swee~Hong~Chan, Hong~Chen, Igor~Pak and Daniel~Soskin,
Correlation inequalities for Schur positivity,
preprint (2026), 41~pp.; \ts {\tt arXiv:2606.06688}.

\bibitem[Cur18]{Cur18}
Radu~Curticapean,
Counting problems in parameterized complexity, in \emph{Proc.\ 13th IPEC} (2018),
LIPIcs \textbf{115}, 1:1–1:18.

\bibitem[Cur21]{Cur21}
Radu~Curticapean,
A full complexity dichotomy for immanant families,
in \emph{Proc.\ 53rd STOC} (2021), 1770--1783.

\bibitem[Cur26]{Cur26}
Radu~Curticapean,
Get permanent results faster by counting stars, preprint (2026), 17~pp.; \ts {\tt arXiv:2611.03636}.

\bibitem[C+15]{CFK+15}
Marek~Cygan, Fedor~V.~Fomin, {\L}ukasz~Kowalik, Daniel~Lokshtanov,
D\'aniel~Marx, Marcin Pilipczuk, Micha{\l}~Pilipczuk and Saket~Saurabh,
\emph{Parameterized algorithms},
Springer, Cham, 2015, 613~pp.

\bibitem[Edm67]{Edm67}
Jack~Edmonds,
Systems of distinct representatives and linear algebra,
\emph{J.\ Res.\ Nat.\ Bur.\ Standards Sect.~B} \textbf{71B} (1967),
no.~4, 241--245.

\bibitem[Fra23]{Fra23}
Christopher~Fraser,
Webs and canonical bases in degree two,
\emph{Comb.\ Theory} \textbf{3} (2023), no.~3, Paper No.~11.

\bibitem[GJ92]{GJ92}
Ian~P.~Goulden and David~M.~Jackson,
Immanants of combinatorial matrices,
\emph{J.~Algebra} \textbf{148} (1992), 305--324.

\bibitem[Iva17]{Iva17}
Dmitri~A.~Ivanov,
Computational complexity of exterior products and multiparticle amplitudes of
noninteracting fermions in entangled states,
\emph{Phys.\ Rev.~A} \textbf{96} (2017), 012322, 4~pp.

\bibitem[KT21]{KT21}
Apoorva~Khare and Terence~Tao,
On the sign patterns of entrywise positivity preservers in fixed dimension,
\emph{Amer.~J.\ Math.} \textbf{143} (2021), 1863--1929.

\bibitem[LPP07]{LPP07}
Thomas~Lam, Alexander~Postnikov and Pavlo~Pylyavskyy,
Schur positivity and Schur log-concavity,
\emph{Amer.~J.\ Math.}~\textbf{129} (2007), 1611--1622.

\bibitem[Lit40]{Lit40}
Dudley~E.~Littlewood,
\emph{The theory of group characters and matrix representations of groups},
Clarendon Press, Oxford, 1940, 292~pp.

\bibitem[MV97]{MV97}
Meena~Mahajan and Viswanathan~Vinay,
Determinant: combinatorics, algorithms, and complexity,
\emph{Chicago J.\ Theoret.\ Comput.\ Sci.} (1997), Art.~5.

\bibitem[MR26]{MR26}
Istvan~Miklos and Cordian~Riener,
$\SP$-hardness proofs of matrix immanants evaluated on restricted matrices,
\emph{Theoret.\ Comput.\ Sci.} \textbf{1062} (2026), Paper No.~115660, 14~pp.

\bibitem[NP25]{NP25}
Son~Nguyen and Pavlo~Pylyavskyy,
Temperley--Lieb crystals,
\emph{Int.\ Math.\ Res.\ Not.\ IMRN} (2025), no.~7, rnaf080, 28~pp.

% \bibitem[OAI26]{OAI26}
% OpenAI, The matrix multiplication exponent is nine fourths,
% preprint (2026),\newline available at \ts
% \href{https://github.com/openai/math/tree/main/preprints/The-matrix-multiplication-exponent-is-nine-fourths-November-24-2026}{\tt github.com/openai/math}.

\bibitem[PS26]{PS26}
Igor~Pak and Daniel~Soskin,
Quantum determinants in polynomial time,
preprint (2026), 27~pp.; \ts {\tt arXiv:2607.13186}.

\bibitem[RS06]{RS06}
Brendon~Rhoades and Mark~Skandera,
Kazhdan--Lusztig immanants and products of matrix minors,
\emph{J.~Algebra} \textbf{304} (2006), 793--811.

\bibitem[RS05]{RS05}
Brendon~Rhoades and Mark~Skandera,
Temperley--Lieb immanants,
\emph{Ann.\ Comb.} \textbf{9} (2005), 451--494.

\bibitem[Roth26]{Roth26}
Marc~Roth, Parameterised counting complexity theory,
\emph{Comput.\ Sci.\ Rev.} \textbf{59} (2026), 100837, 16~pp.

\bibitem[Rys63]{Rys63}
Herbert~J.~Ryser,
\emph{Combinatorial mathematics},
Math.\ Assoc.\ America, 1963, 154~pp.

\bibitem[Shp26]{Shp26}
Amir~Shpilka, Exposition of OpenAI's matrix multiplication in exponent $9/4$
(and an explicit algorithm), ECCC Report TR26-281 (2026), 53~pp.

\bibitem[Sta00]{Sta00}
Richard~P.~Stanley,
Positivity problems and conjectures in algebraic combinatorics,
in \emph{Mathematics: Frontiers and Perspectives},
%(Vladimir~I.~Arnold, Michael~F.~Atiyah, Peter~D.~Lax and Barry~C.~Mazur, eds.),
AMS, Providence, RI, 2000, 295--319.

\bibitem[Str73]{Str73}
Volker~Strassen,
Vermeidung von Divisionen,
\emph{J.\ Reine Angew.\ Math.} \textbf{264} (1973), 184--202.

\bibitem[TL71]{TL71}
Harold~N.~V.~Temperley and Elliott~H.~Lieb,
Relations between the ``percolation'' and ``coloring'' problem\.\ldots,
\emph{Proc.\ Roy.\ Soc.\ London, Ser.~A} \textbf{322} (1971), 251--280.

\bibitem[Val79]{Val79}
Leslie~G.~Valiant,
The complexity of computing the permanent,
\emph{Theoret.\ Comput.\ Sci.} \textbf{8} (1979), 189--201.

\bibitem[Vil26]{Vil26}
Gilles~Villard, On computing the determinant over a ring,
preprint (2026), 11~pp.; \ts {\tt arXiv:} {\tt 2611.07786}.

\bibitem[YWL26]{YWL26}
Zhihao~Yao, Zhiwen~Wang and Sichao~Liu,
An \ts $O^*(1.9845^n)$ \ts algorithm for the permanent over commutative rings,
preprint (2026), 15~pp.; \ts {\tt arXiv:2612.20782}.

\end{thebibliography}
}
\end{document}